\documentclass[11pt,reqno]{amsart}
\usepackage[letterpaper,margin=1.03in,top=1.0in,bottom=1.02in]{geometry}
\usepackage{amsmath,amssymb,mathtools,booktabs}
\usepackage[hidelinks]{hyperref}
\newtheorem{thm}{Theorem}[section]
\newtheorem{prop}[thm]{Proposition}
\newtheorem{lem}[thm]{Lemma}
\newtheorem{cor}[thm]{Corollary}
\theoremstyle{remark}\newtheorem{rem}[thm]{Remark}
\newcommand{\A}{\mathbb A}\newcommand{\Q}{\mathbb Q}\newcommand{\R}{\mathbb R}
\newcommand{\C}{\mathbb C}\newcommand{\Z}{\mathbb Z}\newcommand{\F}{\mathbb F}
\newcommand{\OO}{\mathcal O}\newcommand{\N}{\mathrm N}\newcommand{\tr}{\operatorname{Tr}}
\newcommand{\vol}{\operatorname{vol}}\newcommand{\SL}{\mathrm{SL}}\newcommand{\Sp}{\mathrm{Sp}}
\newcommand{\one}{\mathbf 1}\newcommand{\Sch}{\mathcal S}\newcommand{\wh}{\mathcal W}
\newcommand{\e}{\mathrm e}
\DeclareMathOperator{\Sym}{Sym}
\numberwithin{equation}{section}
\hypersetup{pdftitle={Cubic exponential sums over number fields: First moments and sign changes},pdfauthor={Zhengyu Mao}}
\title[Cubic exponential sums over number fields]{Cubic exponential sums over number fields\\First moments and sign changes}
\author{Zhengyu Mao}
\date{}
\begin{document}
\begin{abstract}
We study the complete exponential sums with phase $x^3-3x$ whose modulus is a nonzero integer $a$ of a number field $F$, normalized by $\sqrt{\N a}$. We prove that their first moment, taken with a smooth weight over an archimedean box containing about $X$ integers, is $O(X^{5/6}\log X)$. This saves a factor $X^{1/6}$ over the trivial bound. The key new idea is a theta construction on the linear group $\SL_2$: the first moment is a Whittaker coefficient of a theta function attached to the symmetric cube. Unlike the cubic metaplectic forms used in earlier work, this construction does not require $F$ to contain the cube roots of unity. The upper bound follows by bounding the theta function by a positive Eisenstein series, and it holds for every cubic polynomial. For balanced boxes we obtain an asymptotic formula with main term $\rho_FX^{5/6}$ and a power-saving error term, where $\rho_F$ is an explicit product of local factors. Over $\Q$ we evaluate $\rho_\Q$, continue the Dirichlet series of the sums to $\Re w>1$ with a simple pole at $w=4/3$, and find agreement with a constant conjectured by Patterson. Finally we study signs. Over $\Q$ each sign occurs for $\gg X/\log X$ squarefree moduli in $(X,2X)$ with a bounded number of prime factors. The proof combines the upper bound with Katz's vertical equidistribution theorem, the large sieve, and a sieve argument of Fouvry and Michel. Over every number field, the moduli of each sign in a suitable box carry a total weight $\gg X/\log X$.
\end{abstract}
\maketitle

\section{Introduction}
Complete exponential sums with a polynomial phase are basic objects of analytic number theory. For a cubic phase and a prime modulus $p$ they have size at most $2\sqrt p$ by Weil's bound, but much less is known about how they vary with the modulus. This paper studies two aspects of this variation for the phase $x^3-3x$, an odd cubic with a nonzero linear term, over an arbitrary number field: the average of the normalized sums, that is, their first moment, and their signs.

The key new idea is a theta construction on the linear group $\SL_2$ (Section~\ref{sectrace}). The earlier results on the first moment of these sums \cite{LP,Louvel} are over the field $\Q(\sqrt{-3})$. They use cubic metaplectic forms, which exist only over fields that contain the cube roots of unity. We show instead that the first moment is a Whittaker coefficient of a theta function on $\SL_2$ itself, obtained from the Weil representation of $\Sp_4$ through the symmetric cube of the standard representation. This construction needs no cube roots of unity. As a consequence all our results hold over an arbitrary number field, and in particular over $\Q$.

\subsection*{The sums}
Let $F$ be a number field of degree $n_F$, with ring of integers $\OO$, absolute discriminant $D_F$, and archimedean algebra $F_\infty=\prod_{v\mid\infty}F_v$. Write $P(x)=x^3-3x$, $\e(t)=\exp(2\pi i t)$, and, for $0\ne a\in\OO$, put
\begin{equation}\label{sumdef}
 S_F(a)=\sum_{x\in\OO/a\OO}\e\!\left(\tr_{F/\Q}\frac{P(x)}a\right),
 \qquad \N a=|N_{F/\Q}(a)|,\qquad t_F(a)=\frac{S_F(a)}{\sqrt{\N a}} .
\end{equation}
The sum is well defined, since each summand depends only on the residue class of $x$ modulo $a\OO$. Indeed, if $x'=x+ay$ with $y\in\OO$, then $a$ divides $P(x')-P(x)$ in $\OO$ because $P$ has integer coefficients, and therefore $\tr_{F/\Q}\bigl((P(x')-P(x))/a\bigr)\in\Z$. The sum $S_F(a)$ is a real number. Since $P$ is odd, the permutation $x\mapsto-x$ of $\OO/a\OO$ replaces each summand by its complex conjugate, so that $\overline{S_F(a)}=S_F(a)$. Replacing $a$ by $-a$ also conjugates each summand, and hence $S_F(-a)=S_F(a)$.

By contrast, $S_F(a)$ is not determined by the ideal $a\OO$ alone. For a unit $u\in\OO^\times$ the substitution $x=uz$ permutes $\OO/a\OO$ and gives
\[
 S_F(ua)=\sum_{z\in\OO/a\OO}\e\!\left(\tr_{F/\Q}\frac{u^2z^3-3z}{a}\right),
\]
which is the sum attached to the polynomial $u^2x^3-3x$. It need not equal $S_F(a)$ when $u^2\ne1$. We therefore index all sums by elements of $\OO$ and not by ideals. When the unit group $\OO^\times$ is infinite, an ideal has infinitely many generators, and a bound on $\N a$ alone does not select finitely many of them. The archimedean weights introduced next do.

\subsection*{First moments}
We average $t_F(a)$ over boxes in the archimedean algebra. Regard $\OO$ as a lattice in $F_\infty$ through the diagonal embedding $a\mapsto(a_v)_{v\mid\infty}$. For $b\in F_\infty^\times$ put $|b|_\infty=\prod_v|b_v|_v$, where $|z|_v=|z|_{\rm eucl}^{d_v}$ and $d_v=[F_v:\R]$; that is, $|\cdot|_v$ is the usual absolute value at a real place and its square at a complex place. In particular $\N a=|a|_\infty$ for $0\ne a\in\OO$. Let $R=(R_v)_{v\mid\infty}$ be a vector of real numbers $R_v\ge1$, write $a/R^3=(a_v/R_v^3)_{v\mid\infty}$, and put
\[
 V=\prod_{v\mid\infty}R_v^{d_v},\qquad X=V^3 .
\]
Fix a weight $H\in C_c^\infty(F_\infty^\times)$. If $H(a/R^3)\ne0$, then $|a_v|_{\rm eucl}\asymp_H R_v^3$ at every archimedean place, and hence $\N a\asymp_H X$. A lattice-point count shows that there are $O_{F,H}(X)$ such elements $a\in\OO$. The pointwise bound $t_F(a)\ll_{F,\epsilon}(\N a)^\epsilon$ of \eqref{pointwise} therefore gives the trivial estimate $O_{F,H,\epsilon}(X^{1+\epsilon})$ for the sum of $|t_F(a)H(a/R^3)|$. Our first result saves a factor $X^{1/6}$ in the signed sum, and shows that this saving is in general best possible.

\begin{thm}[First moment over a number field]\label{mainF}
Let $F$ and $H$ be as above. Uniformly in $R$ with $R_v\ge1$ for all $v$,
\begin{equation}\label{rough}
 \left|\sum_{a\in\OO\setminus\{0\}} t_F(a)H(a/R^3)\right|
 \ll_{F,H} X^{5/6}\log(2X).
\end{equation}
Suppose moreover that $R_v=T$ for every $v$, so that $X=T^{3n_F}$. Then there are a constant $\rho_F$ and an exponent $\delta_F>0$, both depending only on $F$, such that as $T\to\infty$
\begin{equation}\label{mainFu}
 \sum_{a\ne0}t_F(a)H(a/T^3)
 =\rho_F X^{5/6}\int_{F_\infty}H(b)|b|_\infty^{-1/6}\,db
       +O_{F,H}(X^{5/6-\delta_F}).
\end{equation}
Here $a$ ranges over the nonzero elements of $\OO$, and $db$ is the self-dual Haar measure on $F_\infty$, namely Lebesgue measure at each real place and twice Lebesgue measure at each complex place. The constant $\rho_F$ is the explicit product of local factors in \eqref{rhoF}. These factors are defined at every place, including places of residue characteristic $2$ or $3$ and places dividing the different.
\end{thm}

By \eqref{mainFu}, the exponent $5/6$ in \eqref{rough} cannot be lowered whenever $\rho_F\int_{F_\infty}H(b)|b|_\infty^{-1/6}\,db\ne0$. Corollary~\ref{arbitraryP} extends the upper bound \eqref{rough} to every fixed cubic polynomial with coefficients in $\OO$. For a general cubic the sums are complex numbers. The sign theorems below concern only $P(x)=x^3-3x$, for which the sums \eqref{sumdef} are real.

Over $\Q$ the results can be made more precise. Since $S_\Q(-n)=S_\Q(n)$, we restrict to positive moduli and write $S(n)=S_\Q(n)$ and $t(n)=S(n)/\sqrt n$ for $n\ge1$. Let $\chi=\chi_{-3}$ be the nontrivial Dirichlet character modulo $3$, and for $g\in C_c^\infty(0,\infty)$ let $\widetilde g(s)=\int_0^\infty g(v)v^{s-1}dv$ be its Mellin transform. For squarefree $d$ coprime to $6$ put
\[
 f(d)=\prod_{p\mid d}\frac{p-\chi(p)}{p^2-\chi(p)} .
\]
Thus $f$ is multiplicative with $f(p)=1/p+O(1/p^2)$.
\begin{thm}[Rational first moment]\label{mainQ}
Let $g\in C_c^\infty(0,\infty)$, and let $d$ be a squarefree integer coprime to $6$. For $X\ge2$,
\begin{equation}\label{Qlevel}
 \sum_{d\mid n}t(n)g(n/X)
 =\rho_\Q f(d)\widetilde g(5/6)X^{5/6}
 +O_{g,d,\epsilon}(X^{1/2+\epsilon}),
 \quad
 \rho_\Q=\frac{10\,\Gamma(1/3)}{9\sqrt3(2\pi)^{1/3}L(2,\chi)} .
\end{equation}
Moreover, the Dirichlet series $\sum_{n\ge1} S(n)n^{-w}$, which converges absolutely for $\Re w>3/2$, has a meromorphic continuation to $\Re w>1$. Its only singularity in this half-plane is a simple pole at $w=4/3$, with residue $\rho_\Q$.
\end{thm}

Numerically $\rho_\Q=1.19201\ldots$, so that $t(n)$ is positive on average, with mean value of order $X^{-1/6}$ over $n\asymp X$. For $F=\Q$ and an even weight $H(b)=g(|b|)$, formula \eqref{mainFu} is the case $d=1$ of \eqref{Qlevel}, both sides being doubled by the two signs of the modulus. The factor $f(d)$ is the proportion of the main term carried by the moduli divisible by $d$. The error term in \eqref{Qlevel} is not uniform in $d$. Section~\ref{numcheck} compares \eqref{Qlevel} with numerical data.

\subsection*{Comparison with Patterson's conjecture}
Patterson \cite{PattersonI,Patterson} studied the sums
\[
 S(Ax^3+Bx;n)=\sum_{x\bmod n}\e\Bigl(\frac{Ax^3+Bx}{n}\Bigr)
\]
for integers $A\ne0$, $B$ and positive integers $n$, without normalization. In this notation $S(n)=S(x^3-3x;n)$. Conjecture~2.2 of \cite{Patterson} predicts that
\begin{equation}\label{pattconj}
 \sum_{n\le X}S(Ax^3+Bx;n)\sim k(A,B)\,X^{4/3}\qquad(X\to\infty),
\end{equation}
and gives a formula for $k(A,B)$ as a product over primes. For $(A,B)=(1,-3)$ only the prime $3$ contributes to this product, with the factor $1+3^{-2}$, and the formula becomes
\begin{equation}\label{pattconst}
 k(1,-3)=\frac{10}{9}\cdot\frac{(2\pi)^{2/3}}{4\,\Gamma(2/3)L(2,\chi)}
          =\frac34\,\rho_\Q .
\end{equation}
The second equality follows from $\Gamma(1/3)\Gamma(2/3)=2\pi/\sqrt3$.

Theorem~\ref{mainQ} confirms this prediction for smooth weights. On the one hand, \eqref{Qlevel} with $d=1$, applied to the function $v^{1/2}g(v)$, gives
\begin{equation}\label{pattsmooth}
 \sum_{n\ge1}S(n)g(n/X)
 =\rho_\Q\,\widetilde g(4/3)X^{4/3}+O_{g,\epsilon}(X^{1+\epsilon}).
\end{equation}
On the other hand, if \eqref{pattconj} holds for $(A,B)=(1,-3)$, then partial summation gives the main term $\frac43k(1,-3)\,\widetilde g(4/3)X^{4/3}$ for the same sum. By \eqref{pattconst} the two main terms agree. The factor $3/4$ in \eqref{pattconst} is the passage from the residue $\rho_\Q$ of the Dirichlet series at $w=4/3$ to the coefficient of the sharp sum. Thus the smoothed sums for $x^3-3x$ have a main term with the constant predicted by Patterson, and a power-saving error term.

We do not prove \eqref{pattconj} itself. The error term in \eqref{pattsmooth} depends on the weight $g$, and the passage to the sharp cutoff $n\le X$ remains to be justified. For the pure cubic $Ax^3$ a sharp asymptotic formula is known \cite[Thm.~2.1]{Patterson}. Patterson's earlier conjecture on the bias of cubic Gauss sums concerns sums over prime moduli and is a different statement. It was proved by Dunn and Radziwi\l\l\ \cite{DR} under the generalized Riemann hypothesis.

\subsection*{Sign changes}
Our second group of results concerns the signs of the sums. The first is over $\Q$ and restricts the moduli to squarefree integers with a bounded number of prime factors. The second holds over every number field, without such a restriction.

\begin{thm}[Sign changes]\label{signthm}
There is an integer $u_0$ with the following property. For every fixed integer $u\ge u_0$, for either choice of sign, and for all $X$ sufficiently large in terms of $u$,
\[
 \#\{X<n<2X: n\text{ squarefree},\ P^-(n)\ge X^{1/u},\ \pm S(n)>0\}
 \gg_u X/\log X .
\]
Here $P^-(n)$ denotes the least prime factor of $n$. Every $n$ counted here has at most $u$ prime factors as soon as $X>2^u$.
\end{thm}

\begin{thm}[Sign changes over a number field]\label{signF}
For every number field $F$ there is a compact set $\mathcal K\subset F_\infty^\times$, contained in $\{b:1<|b|_\infty<2\}$, such that for either choice of sign and all sufficiently large $X$,
\[
 \sum_{\substack{a\in\OO\\a/X^{1/n_F}\in\mathcal K}}\max(\pm t_F(a),0)\gg_F X/\log X.
\]
Here $X^{1/n_F}$ is a positive real number dividing every component of $a$, so each $a$ in the sum satisfies $X<\N a<2X$. In particular, for every $\epsilon>0$ there are $\gg_{F,\epsilon}X^{1-\epsilon}$ elements $a\in\OO$ with $a/X^{1/n_F}\in\mathcal K$ and $\pm S_F(a)>0$.
\end{thm}

The interest of the two sign theorems lies in the set of moduli and in the number of sign changes, and not in the mere existence of both signs. Over all positive integers both signs occur for an elementary reason. For example, by the evaluation of $S(n)$ at prime powers (Remark~\ref{sevenrem}),
\[
 t(7^{2j})=2\cos\bigl(4\pi/7^{2j}\bigr)>0,\qquad
 t(7^{2j+1})=-2\sin\bigl(4\pi/7^{2j+1}\bigr)<0\qquad(j\ge1).
\]
In contrast, Theorem~\ref{signthm} produces both signs among the squarefree integers in $(X,2X)$ without prime factors below $X^{1/u}$. There are $\asymp_uX/\log X$ such integers, so that each sign occurs for a positive proportion of them. Theorem~\ref{signF} concerns all elements of a box in $\OO$. The box contains $\asymp_FX$ elements and $t_F(a)\ll(\N a)^\epsilon$, so that the lower bound $X/\log X$ for the positive and negative parts is close to the largest possible.

\subsection*{Relation to earlier work}
The first moment of the sums attached to $x^3-3x$ has been studied before over the Eisenstein field $K=\Q(\sqrt{-3})$, by means of cubic metaplectic forms. Let $\omega$ be a primitive cube root of unity, so that $\OO_K=\Z[\omega]$.

At the level of finite fields, the connection with metaplectic forms goes back to an identity of Duke and Iwaniec \cite{DI}. Over a finite field whose number of elements is congruent to $1$ modulo $3$, it expresses a cubic exponential sum with a nonzero linear term as a Kloosterman sum twisted by a character of order three. Livn\'e and Patterson \cite[Thm.~1.2]{LP} used cubic metaplectic forms to show that the first moment of the normalized sums over $\Z[\omega]$ has a main term of order $X^{5/6}$, and they computed its coefficient for moduli divisible by a squarefree element. Their moduli satisfy $a\equiv1\pmod3$, a condition that selects one generator of each ideal prime to $3$. Theorem~\ref{mainF} counts all generators instead, and the example at the end of Section~\ref{secmain} gives the constant for $K$ in this normalization.

Louvel \cite[Thms.~1.1 and~1.3]{Louvel} proved a smoothed first-moment estimate over $\Z[\omega]$ with explicit dependence on the level. Adapting the sieve of Fouvry and Michel for Kloosterman sums \cite{FM}, he deduced that there are $\gg X/\log X$ moduli $a\in\Z[\omega]$ of each sign with $X\le\N a<2X$ all of whose prime factors have norm at least $X^{1/u}$, for an explicit $u\le60$. His theorem concerns the same polynomial $x^3-3x$.

The present paper differs from these works in two ways. First, and most importantly, the method is different. We use the theta construction on the linear group $\SL_2$ described at the beginning of this introduction, and no metaplectic forms. It gives the first moment over every number field $F$, whether or not $F$ contains $\omega$. Second, Theorem~\ref{signthm} is the analogue over $\Z$ of Louvel's sign theorem, for squarefree moduli. It uses the same sieve, but our value of $u_0$ is not explicit.




\subsection*{Outline of the proofs}
The starting point, and the key new idea, is to interpret the first moment as an automorphic period on the linear group $\SL_2$. In Section~\ref{sectrace} we attach a theta function $\Theta_\phi$ on $\SL_2$ to the Weil representation of the symmetric cube, and the identity \eqref{bridge} expresses the left side of \eqref{rough} as a Whittaker coefficient of $\Theta_\phi$ evaluated at a diagonal element determined by $R$. This is the linear side of the cubic lifting of Mao and Rallis \cite{MR}. The diagonal torus acts on the symmetric cube with weights $3$ and $1$, so that a modulus of norm $X$ corresponds to a dilation by $X^{1/3}$. This is the source of the exponent $1/3$ for the sums normalized by $1/\N a$, and hence of $5/6=1/3+1/2$ in Theorem~\ref{mainF}.

The upper bound \eqref{rough} follows by majorizing $|\Theta_\phi|$ by a positive, absolutely convergent Eisenstein series (Proposition~\ref{major}), whose constant term \eqref{Epos} is explicit. For the asymptotic formula \eqref{mainFu} we subtract from $\Theta_\phi$ an Eisenstein series with the same constant term. The difference is square integrable, and its Whittaker coefficient is small by the effective equidistribution of expanding horospheres \cite{Edwards}. The Whittaker coefficient of the Eisenstein series is a product of local Jacquet integrals \eqref{jac}, which gives $\rho_F$.

The sign theorems compare an absolute first moment with a signed one. Section~\ref{secabs} gives a lower bound $\gg X/\log X$ for the sum of $|t_F(a)|$ over products of three prime elements. It rests on the equidistribution of the local factors, a consequence of Katz's monodromy theorem \cite{Katz,KS}, and on a large sieve for the lattice $\OO$. Theorem~\ref{signF} follows at once, since by \eqref{rough} the signed sum over the whole box is smaller. No sieve is used there, and so the moduli are not restricted to almost primes. For Theorem~\ref{signthm} the signed sum must be restricted to integers without small prime factors, which we do in Section~\ref{secsieve} with the sieve of Fouvry and Michel \cite{FM}. The sieve requires a bound for the signed moments over $d\mid n$, on average over squarefree $d$ up to a small power of $X$. This is supplied by the bound \eqref{unifcoarse}, a version of \eqref{rough} over $\Q$ that is uniform in $d$. Like \eqref{rough}, it uses only the absolutely convergent Eisenstein series. The asymptotic formula \eqref{Qlevel} is not needed for the sign theorems.

All sums in this paper carry smooth weights. This suffices for the sign theorems: to bound from below the number of moduli of a given sign in a dyadic range, one takes a nonnegative smooth weight supported in that range.

\subsection*{Organization}
Section~\ref{sectrace} sets up the Weil representation and proves the identity \eqref{bridge}. Section~\ref{secmajor} proves the upper bound \eqref{rough}, Corollary~\ref{arbitraryP}, and the uniform bound \eqref{unifcoarse}. Section~\ref{secmain} proves the asymptotic formula \eqref{mainFu} and computes $\rho_F$. Section~\ref{secrational} treats the rational case: it evaluates $\rho_\Q$, proves Theorem~\ref{mainQ}, and reports a numerical check. Section~\ref{secabs} contains the absolute first moment and the proof of Theorem~\ref{signF}, and Section~\ref{secsieve} the sieve and the proof of Theorem~\ref{signthm}.

\subsection*{AI use acknowledgment} The author is not an expert in analytic number theory and benefited substantially from the assistance of Claude and GPT models in developing and carrying out several of the analytic arguments in this paper. The author takes responsibility for the mathematical statements and arguments presented here. One motivation for undertaking this work is the hope that the use of theta functions and Eisenstein series in the proof may provide a useful new input to the study of exponential sums and suggest further connections between automorphic methods and analytic number theory.

\section{The first moment as Whittaker coefficient}\label{sectrace}
The aim of this section is the identity \eqref{bridge}, which expresses the first moment as a Whittaker coefficient of a theta function on $\SL_2$. The theta function comes from the Weil representation of $\Sp_4$, restricted to $\SL_2$ through the symmetric cube. We first recall this construction, then write the representation in explicit coordinates, and finally compute the Whittaker coefficient.

\subsection{Notation and measures}
Let $G=\SL_2$, let $B$ be its upper triangular Borel subgroup, and let $N$ be the unipotent radical of $B$. Write
\[
 n(v)=\begin{pmatrix}1&v\\0&1\end{pmatrix},\qquad
 a(y)=\begin{pmatrix}y&0\\0&y^{-1}\end{pmatrix},\qquad
 w=\begin{pmatrix}0&1\\-1&0\end{pmatrix}.
\]
Let $\A$ be the adele ring of $F$. For a place $v$ let $F_v$ be the completion and $|\cdot|_v$ the normalized absolute value, and put $|y|_\A=\prod_v|y_v|_v$. For finite $v$ let $\OO_v$ be the ring of integers of $F_v$, $\varpi$ a uniformizer, $q_v$ the order of the residue field, and $\mathfrak d_v$ the local component of the different $\mathfrak d$ of $F$. A subscript $f$ denotes the product over the finite places, and $\widehat\OO=\prod_{v<\infty}\OO_v$.

We use the additive character $\psi=\psi_\Q\circ\tr_{F/\Q}=\prod_v\psi_v$ of $F\backslash\A$, where $\psi_{\Q,\infty}(x)=\e(x)$ and $\psi_{\Q,p}(x)=\e(-\{x\}_p)$, with $\{x\}_p\in\Z[1/p]$ the $p$-adic fractional part of $x$. For finite $v$ the character $\psi_v$ is trivial on $\mathfrak d_v^{-1}$ and on no larger fractional ideal. Since $\psi$ is trivial on $F$,
\begin{equation}\label{psifin}
 \psi_f(\xi)=\psi_\infty(\xi)^{-1}=\e(-\tr_{F/\Q}\xi)\qquad(\xi\in F).
\end{equation}
Each $F_v$ carries the Haar measure that is self-dual for $\psi_v$. This is Lebesgue measure on $\R$, the measure $dz=2\,d\Re z\,d\Im z$ on $\C$, and the measure with $\vol(\OO_v)=|\mathfrak d_v|_v^{1/2}$ at a finite place. The product measure on $\A$ satisfies $\vol(F\backslash\A)=1$, and $\prod_{v<\infty}\vol(\OO_v)=D_F^{-1/2}$.

\subsection{The symmetric cube and the Weil representation}
Let $W=\Sym^3(F^2)$ be the third symmetric power of the standard representation of $G$. If $e_1,e_2$ is the standard basis of $F^2$, then $W$ has the basis $e_1^3,\ e_1^2e_2,\ e_1e_2^2,\ e_2^3$, and $a(y)$ acts on these vectors by $y^3,\ y,\ y^{-1},\ y^{-3}$. The determinant is a $G$-invariant alternating form on $F^2$. Its third symmetric power is a nondegenerate $G$-invariant bilinear form on $W$, and it is again alternating because $3$ is odd. Hence the action of $G$ on $W$ is a homomorphism of algebraic groups
\[
 \iota\colon G\longrightarrow\Sp(W)\simeq\Sp_4
\]
defined over $F$.

We recall the Weil representation. For each place $v$ the group $\Sp(W)(F_v)$ has a central extension $\mathrm{Mp}(W)(F_v)$ by $\{\pm1\}$, the metaplectic group. The extension is nontrivial unless $v$ is complex. The character $\psi_v$ determines a unitary representation $\omega_{\psi_v}$ of $\mathrm{Mp}(W)(F_v)$, the Weil representation. A decomposition $W=W^+\oplus W^-$ into maximal isotropic subspaces realizes $\omega_{\psi_v}$ on the Schwartz space $\Sch(F_v^2)$ (the Schr\"odinger model). In this model an element that preserves $W^+$ acts by a linear change of variables followed by multiplication by $\psi_v$ of a quadratic form, and an element that exchanges $W^+$ and $W^-$ acts by a Fourier transform. These operators are determined by the element of $\Sp(W)(F_v)$ only up to sign, which is the reason for the cover. Globally one obtains a double cover $\mathrm{Mp}(W)(\A)$ of $\Sp(W)(\A)$ and a representation $\omega_\psi$ on the Schwartz--Bruhat space $\Sch(\A^2)$. By a theorem of Weil, the group $\Sp(W)(F)$ lifts canonically to $\mathrm{Mp}(W)(\A)$, and the functional $\phi\mapsto\sum_{\xi\in F^2}\phi(\xi)$ is invariant under the lifted group.

To obtain a representation of $G(\A)$ itself, and not of a double cover of it, we lift $\iota$ to the metaplectic group. It is well known that this is possible: for every place $v$ there is a unique homomorphism $\tilde\iota_v\colon G(F_v)\to\mathrm{Mp}(W)(F_v)$ lifting $\iota$, these homomorphisms define a homomorphism $\tilde\iota\colon G(\A)\to\mathrm{Mp}(W)(\A)$, and on $G(F)$ it agrees with the canonical lift of $\Sp(W)(F)$; see \cite{MR}. In the classification of \cite{BD}, the pullback of the metaplectic extension along $\iota$ corresponds to the even integer $3^2+1^2=10$, which is why it splits, and the lift is unique because $\SL_2(F_v)$ is a perfect group.

We write $\omega=\omega_\psi\circ\tilde\iota=\bigotimes_v\omega_v$ for the resulting representation of $G(\A)$ on $\Sch(\A^2)$. For $\phi\in\Sch(\A^2)$ the theta function
\[
 \Theta_\phi(g)=\sum_{(r,s)\in F^2}(\omega(g)\phi)(r,s)\qquad(g\in G(\A))
\]
is left invariant under $G(F)$, by the compatibility of $\tilde\iota$ with the canonical lift and the theorem of Weil quoted above. The series converges absolutely and locally uniformly in $g$.

\subsection{Explicit formulas}
Let $W^+$ be spanned by $e_1^3,e_1^2e_2$ and $W^-$ by $e_1e_2^2,e_2^3$. These are the sums of the weight spaces of $a(y)$ with positive and with negative weights. Both are maximal isotropic, because an invariant form pairs the weight $k$ only with the weight $-k$. The Borel subgroup $B$ preserves $W^+$, and $w$ exchanges $W^+$ and $W^-$. In the corresponding Schr\"odinger model one can choose coordinates $(r,s)$, on which $a(y)$ acts with the weights $3$ and $1$, such that for $\phi\in\Sch(F_v^2)$ or $\phi\in\Sch(\A^2)$
\begin{align}
 (\omega(n(v))\phi)(r,s)&=\psi(Q_v(r,s))\,\phi(r,s+rv),&
 Q_v(r,s)&=-r^2v^3-3rsv^2-3s^2v,\label{weilN}\\
 (\omega(a(y))\phi)(r,s)&=\eta(y)|y|^2\phi(y^3r,ys).\label{weilA}
\end{align}
Here $\eta=\prod_v\eta_v$ is a character of $\A^\times$ with values in $\{\pm1\}$, which is determined in Lemma~\ref{etalem} below. In \eqref{weilN} the subscript of $Q_v$ is the variable $v\in F_v$ or $v\in\A$, and not a place.

We explain the shape of these formulas. For $r\ne0$ one has
\begin{equation}\label{Qcube}
 Q_v(r,s)=-\frac{(s+rv)^3-s^3}{r},
\end{equation}
and therefore $Q_u(r,s)+Q_v(r,s+ru)=Q_{u+v}(r,s)$, the sum being telescopic. This is the condition for \eqref{weilN} to define a representation of $N$. Likewise $Q_v(y^3r,ys)=Q_{y^2v}(r,s)$, which is the compatibility of \eqref{weilN} and \eqref{weilA} with the relation $a(y)n(v)a(y)^{-1}=n(y^2v)$. In \eqref{weilA} the factor $|y|^2$ makes the dilation $(r,s)\mapsto(y^3r,ys)$ unitary. The element $\iota(a(y))$ acts on $W^+$ with determinant $y^4$, which is a square. For this reason each of its two lifts to $\mathrm{Mp}(W)(F_v)$ acts by $\pm|y|_v^2\phi(y^3r,ys)$, with no further scalar. The sign of the lift $\tilde\iota_v(a(y))$ is $\eta_v(y)$. It is multiplicative in $y$, because $\omega_v\circ a$ and the dilation are both homomorphisms.

The Weyl element acts by a Fourier transform. With the self-dual measures,
\begin{equation}\label{weilW}
 (\omega_v(w)\phi)(r,s)=c_v\int_{F_v^2}\phi(r',s')\,\psi_v\bigl(\varepsilon(rr'+3ss')\bigr)\,dr'\,ds' ,
\end{equation}
where $\varepsilon\in\{\pm1\}$ is a sign independent of $v$ and $c_v$ is a complex number with $|c_v|=|3|_v^{1/2}$. The pairing $rr'+3ss'$ is diagonal because $w$ exchanges the weight spaces of weight $k$ and $-k$. Its coefficients are determined up to a common sign by \eqref{weilN} and \eqref{weilA}. They are units at every finite place not dividing $3$. The absolute value of $c_v$ follows from unitarity. In particular
\begin{equation}\label{origin}
 (\omega_v(w)\phi)(0,0)=c_v\int_{F_v^2}\phi(r,s)\,dr\,ds .
\end{equation}
Since $w\in G(F)$, the operator $\omega(w)$ on $\Sch(\A^2)$ is the one given by the canonical lift of $\Sp(W)(F)$, and so $\prod_vc_v=1$. Indeed, the determinant of the rational pairing has adelic absolute value one, and the global Weil index is one.

We call a finite place $v$ \emph{good} if $v\nmid6\mathfrak d$. At a good place $\psi_v$ is trivial on $\OO_v$ but not on $\varpi^{-1}\OO_v$, $\vol(\OO_v)=1$, and $2$ and $3$ are units. Let $(\frac{\cdot}{\mathfrak p})$ denote the quadratic residue symbol of the residue field.

\begin{lem}\label{etalem}
Let $v$ be a good place and let $x\in F_v$ with $|x|_v=q_v^k$. Put
\[
 I_v(x)=\int_{F_v^2}\bigl(\omega_v(n(x))\one_{\OO_v^2}\bigr)(r,s)\,dr\,ds .
\]
Then
\begin{equation}\label{Igood}
 I_v(x)=1\quad(k\le0),\qquad
 I_v(x)=\Bigl(\frac{-3}{\mathfrak p}\Bigr)^{k}q_v^{-2k}\quad(k\ge1).
\end{equation}
Moreover $c_v=1$, the character $\eta_v$ is unramified, and $\eta_v(\varpi)=(\frac{-3}{\mathfrak p})$. Consequently $\eta$ is the quadratic Hecke character of $F$ attached to the extension $F(\mu_3)=F(\sqrt{-3})$, that is, $\eta(y)=(y,-3)_\A$ is the product of the local Hilbert symbols. It is trivial if and only if $\mu_3\subset F$.
\end{lem}
\begin{proof}
By \eqref{weilN} and the substitution $s\mapsto s-rx$,
\[
 I_v(x)=\int_{\OO_v^2}\psi_v\bigl(Q_x(r,s-rx)\bigr)\,dr\,ds
       =\int_{\OO_v^2}\psi_v\bigl(-x^3r^2+3x^2rs-3xs^2\bigr)\,dr\,ds .
\]
If $x\in\OO_v$ the integrand is $1$ and $I_v(x)=1$. Let $k\ge1$. Completing the square gives
\[
 -x^3r^2+3x^2rs-3xs^2=-x^3\Bigl(r-\frac{3s}{2x}\Bigr)^2-\frac{3x}{4}\,s^2 ,
\]
and $3s/(2x)\in\OO_v$. Hence
\[
 I_v(x)=G(-x^3)\,G(-3x/4),\qquad G(A)=\int_{\OO_v}\psi_v(Az^2)\,dz .
\]
Recall the evaluation of the Gauss integral for $A=A_0\varpi^{-m}$ with $A_0\in\OO_v^\times$ and $m\ge1$. If $m$ is even, then $G(A)=q_v^{-m/2}$. If $m$ is odd, then $G(A)=q_v^{-m/2}(\frac{A_0}{\mathfrak p})\gamma_v$, where $\gamma_v=q_v^{-1/2}\sum_{z\in\OO_v/\varpi}\psi_v(z^2/\varpi)$ is a normalized Gauss sum with $\gamma_v^2=(\frac{-1}{\mathfrak p})$. In our case $m=3k$ and $m=k$, which have the same parity. For even $k$ we obtain $I_v(x)=q_v^{-2k}$. For odd $k$ the leading units are $-x_0^3$ and $-3x_0/4$, where $x=x_0\varpi^{-k}$. Their product is $3$ times a square, and so
\[
 I_v(x)=q_v^{-2k}\Bigl(\frac{3}{\mathfrak p}\Bigr)\gamma_v^2=q_v^{-2k}\Bigl(\frac{-3}{\mathfrak p}\Bigr).
\]
This proves \eqref{Igood}.

Put $\phi_0=\one_{\OO_v^2}$. Since $3$ is a unit, \eqref{weilW} gives $\omega_v(w)\phi_0=c_v\phi_0$. For $|x|_v=q_v^k$ with $k\ge1$ we apply both sides of the matrix identity
\[
 w\,n(x)\,w=n(-1/x)\,a(-1/x)\,w\,n(-1/x)
\]
to $\phi_0$ and evaluate at the origin. By \eqref{origin} the left side gives $c_v^2I_v(x)$. On the right side $n(-1/x)$ fixes $\phi_0$, because $-1/x\in\OO_v$, and it does not change the value of a function at the origin. By \eqref{weilA} and \eqref{origin} the right side gives $\eta_v(-1/x)|x|_v^{-2}c_v$. Comparing with \eqref{Igood} we find
\[
 c_v\Bigl(\frac{-3}{\mathfrak p}\Bigr)^{k}=\eta_v(-1/x)\qquad(|x|_v=q_v^k,\ k\ge1).
\]
The left side depends only on $k$, and hence $\eta_v$ is trivial on $\OO_v^\times$. Taking $k=2$ gives $c_v=\eta_v(\varpi)^2=1$, and then $k=1$ gives $\eta_v(\varpi)=(\frac{-3}{\mathfrak p})$.

Finally, $\eta$ is trivial on $F^\times$. Indeed, for $y\in F^\times$ the canonical lift of $\iota(a(y))$ acts on $\Sch(\A^2)$ by $\phi\mapsto\phi(y^3r,ys)$, and $|y|_\A=1$. Thus $\eta$ is a quadratic Hecke character, and at every good place it agrees with the character of $F(\sqrt{-3})/F$. Two Hecke characters that agree at almost all places are equal.
\end{proof}

\subsection{Unfolding}
Set $[G]=G(F)\backslash G(\A)$ and $[N]=N(F)\backslash N(\A)\simeq F\backslash\A$. For $\phi\in\Sch(\A^2)$ we shall use, besides $\Theta_\phi$, the function
\begin{equation}\label{deffphi}
 f_\phi(g)=(\omega(g)\phi)(0,0),
\end{equation}
which is the term $(r,s)=(0,0)$ of $\Theta_\phi(g)$. For a continuous function $\Phi$ on $[G]$ define its Whittaker coefficient
\[
 \wh_\Phi(g)=\int_{F\backslash\A}\Phi(n(v)g)\,\psi(3v)\,dv .
\]
Note that $\Theta_\phi(gg')=\Theta_{\omega(g')\phi}(g)$, and hence
\begin{equation}\label{translate}
 \wh_{\Theta_\phi}(g)=\wh_{\Theta_{\omega(g)\phi}}(1).
\end{equation}

\begin{rem}
We explain the relationship with the relative trace formula in \cite{MR}. For $h\in C_c^\infty(G(\A))$ let $K_h(g,k)=\sum_{\gamma\in G(F)}h(g^{-1}\gamma k)$ be the usual automorphic kernel. Unfolding the sum over $\gamma$ against the integral over $[G]$ gives
\[
 \int_{[N]}\int_{[G]} K_h(g,n(v))\Theta_\phi(g)\,dg\,\psi(3v)\,dv
 =\wh_{\Theta_{\phi'}}(1),\qquad
 \phi'=\int_{G(\A)}h(k)\,\omega(k^{-1})\phi\,dk .
\]
The unfolding is justified by the compact support of $h$ and the compactness of $[N]$. The left side is the distribution of a relative trace formula on $G$ for the pair consisting of the Whittaker period and the pairing with a theta function. It is the linear side of the comparison of Mao and Rallis \cite{MR}. Since $\phi'$ is again a Schwartz--Bruhat function, we may work directly with the Whittaker coefficient of $\Theta_\phi$. The next proposition is the geometric expansion of this distribution.
\end{rem}

\begin{prop}\label{geometric}
For $\phi\in\Sch(\A^2)$ one has
\begin{equation}\label{unfold}
 \wh_{\Theta_\phi}(1)=\phi(0,1)+\phi(0,-1)+
 \sum_{a\in F^\times}\int_\A \phi(-a,z)\psi(P(z)/a)\,dz .
\end{equation}
Suppose that $\phi=\phi_\infty\otimes\phi_f$ with $\phi_f=\one_{\widehat\OO^2}$. Then the term for $a$ in \eqref{unfold} vanishes unless $a\in\OO$, and for $0\ne a\in\OO$ it equals
\begin{equation}\label{unfoldfin}
 D_F^{-1/2}\,\frac{S_F(a)}{\N a}\int_{F_\infty}\phi_\infty(-a,z)\,\psi_\infty(P(z)/a)\,dz .
\end{equation}
\end{prop}
\begin{proof}
By \eqref{weilN},
\[
 \wh_{\Theta_\phi}(1)=\int_{F\backslash\A}\sum_{(r,s)\in F^2}\psi(Q_v(r,s))\,\phi(r,s+rv)\,\psi(3v)\,dv .
\]
The sum converges absolutely and uniformly on compact sets, so that we may integrate term by term.

Consider first the terms with $r=0$. Then $Q_v(0,s)=-3s^2v$, and the term is $\phi(0,s)\int_{F\backslash\A}\psi(3(1-s^2)v)\,dv$. The integral is $1$ if $s^2=1$ and $0$ otherwise. This gives $\phi(0,1)+\phi(0,-1)$.

Now fix $r\ne0$. By \eqref{Qcube} the term for $(r,s)$ is the integral over $F\backslash\A$ of
\[
 \psi\Bigl(-\frac{(s+rv)^3}{r}+\frac{s^3}{r}+3v\Bigr)\phi(r,s+rv).
\]
Put $v'=v+s/r$. Since $s^3/r$ and $3s/r$ lie in $F$, where $\psi$ is trivial, this function equals $\psi(-(rv')^3/r+3v')\,\phi(r,rv')$. As $s$ runs over $F$, the translates of $F\backslash\A$ by $s/r$ cover $\A$ exactly once. The sum over $s$ of these terms is therefore
\[
 \int_\A\psi\Bigl(-\frac{(rv)^3-3rv}{r}\Bigr)\phi(r,rv)\,dv
 =\int_\A\psi\bigl(-P(z)/r\bigr)\phi(r,z)\,dz ,
\]
where we substituted $z=rv$ and used that multiplication by $r\in F^\times$ preserves the measure on $\A$. Writing $a=-r$ gives \eqref{unfold}.

For the second assertion, the term for $a$ in \eqref{unfold} is the product of the archimedean integral in \eqref{unfoldfin} and the finite integral $\one_{\widehat\OO}(a)\int_{\widehat\OO}\psi_f(P(z)/a)\,dz$. Let $0\ne a\in\OO$. As in the introduction, $(P(z+at)-P(z))/a\in\widehat\OO$ for $z,t\in\widehat\OO$, and $\psi_f$ is trivial on $\widehat\OO$. This holds also at the places dividing $\mathfrak d$, where $\psi_v$ is trivial on the larger ideal $\mathfrak d_v^{-1}$. The integrand is therefore constant on the cosets of $a\widehat\OO$ in $\widehat\OO$. Each coset has volume $D_F^{-1/2}/\N a$, and the cosets correspond to the classes $z\in\OO/a\OO$. By \eqref{psifin} the finite integral equals
\[
 \frac{D_F^{-1/2}}{\N a}\sum_{z\in\OO/a\OO}\e\!\left(-\tr_{F/\Q}\frac{P(z)}{a}\right)
 =D_F^{-1/2}\,\frac{S_F(a)}{\N a},
\]
where the last step is the substitution $z\mapsto-z$.
\end{proof}

\subsection{Realizing the arithmetic weight exactly}
We now choose the archimedean test function so that the archimedean integral in \eqref{unfoldfin} reproduces the weight $H(a/R^3)$. For $b\in F_\infty^\times$ put $h(b)=|b|_\infty^{1/2}H(b)$. Choose $h_0\in C_c^\infty(F_\infty)$ with $\int_{F_\infty}h_0(z)\,dz=1$, and define
\begin{equation}\label{varweight}
 q_R(b,z)=h(-b)\,h_0(z)\,\psi_\infty\!\left(\frac{z^3-3R^{-2}z}{b}\right)
 \qquad(b\in F_\infty^\times,\ z\in F_\infty).
\end{equation}
Here products and quotients in $F_\infty$ are taken componentwise, and we set $q_R(b,z)=0$ if some component of $b$ vanishes. We regard $q_R$ as a function in the Schr\"odinger model $\Sch(F_\infty^2)$ of Section~\ref{sectrace}, with $(b,z)$ in the place of the coordinates $(r,s)$. It depends on the weight $H$ through $h$, on the auxiliary function $h_0$, and on $R$. Since the support of $h$ is a compact subset of $F_\infty^\times$ and $R_v\ge1$, the functions $q_R$ are smooth and compactly supported, and they form a bounded subset of $\Sch(F_\infty^2)$ as $R$ varies.

We regard $R^{-1}=(R_v^{-1})_{v\mid\infty}$ as an idele whose finite components are $1$. The same convention applies to every archimedean idele below. Then $|R^{-1}|_\A=V^{-1}$ and $\eta(R^{-1})=1$, because the components of $R$ are positive real numbers. By \eqref{weilA},
\begin{equation}\label{dilate}
 \bigl(\omega(a(R^{-1}))q_R\bigr)(r,s)=V^{-2}\,q_R(R^{-3}r,R^{-1}s),
\end{equation}
and $a(R^{-1})$ fixes $\phi_f=\one_{\widehat\OO^2}$.

\begin{prop}\label{bridgeprop}
With $\phi_f=\one_{\widehat\OO^2}$ one has
\begin{equation}\label{bridge}
 \sum_{a\ne0} t_F(a)H(a/R^3)=D_F^{1/2}X^{1/2}V\,
      \wh_{\Theta_{q_R\otimes\phi_f}}(a(R^{-1})).
\end{equation}
\end{prop}
\begin{proof}
By \eqref{translate} the Whittaker coefficient on the right is $\wh_{\Theta_\phi}(1)$ for $\phi=\omega(a(R^{-1}))q_R\otimes\phi_f$, and we apply Proposition~\ref{geometric} to this $\phi$. The two terms $\phi(0,\pm1)$ vanish, since $q_R$ vanishes when its first argument is $0$. For $0\ne a\in\OO$, by \eqref{dilate} and \eqref{varweight},
\[
 \phi_\infty(-a,z)=V^{-2}\,q_R\bigl(-a/R^3,z/R\bigr)
 =V^{-2}\,h(a/R^3)\,h_0(z/R)\,\psi_\infty\!\left(-\frac{z^3-3z}{a}\right).
\]
The last factor cancels $\psi_\infty(P(z)/a)$ in \eqref{unfoldfin}. This is the purpose of the term $3R^{-2}z$ in \eqref{varweight}. The archimedean integral is therefore
\[
 V^{-2}h(a/R^3)\int_{F_\infty}h_0(z/R)\,dz=V^{-1}h(a/R^3)
 =V^{-1}X^{-1/2}(\N a)^{1/2}H(a/R^3),
\]
because $|a/R^3|_\infty=\N a/X$. Multiplying by $D_F^{-1/2}S_F(a)/\N a$ and summing over $a$ gives
\[
 \wh_{\Theta_\phi}(1)=D_F^{-1/2}X^{-1/2}V^{-1}\sum_{a\ne0}t_F(a)H(a/R^3).\qedhere
\]
\end{proof}

For $F=\Q$ and an even weight $H$, the left side of \eqref{bridge} counts each positive modulus twice, once for each sign.

\section{An upper bound from a positive Eisenstein series}\label{secmajor}
This section proves the upper bound \eqref{rough} of Theorem~\ref{mainF}, which we restate as Theorem~\ref{upperthm}. The proof rests on a single idea: the theta function is bounded, at every point of $G(\A)$, by a fixed Eisenstein series with positive terms (Proposition~\ref{major}). We then give two extensions of the theorem, to arbitrary cubic polynomials (Corollary~\ref{arbitraryP}) and, over $\Q$, to moduli divisible by $d$ with uniformity in $d$ (Proposition~\ref{levelprop}).

\subsection{The idea}
By the identity \eqref{bridge}, the bound \eqref{rough} is equivalent to
\begin{equation}\label{goal}
 \wh_{\Theta_{q_R\otimes\phi_f}}(a(R^{-1}))\ll_{F,H}\log(2X).
\end{equation}
The argument has three steps.
\begin{enumerate}
\item We discard the character: $|\wh_\Theta(g)|\le\int_{[N]}|\Theta(n(v)g)|\,dv$.
\item We bound $|\Theta_\phi|\le C\,E^+(\cdot,\lambda)$ on all of $G(\A)$. Here $E^+$ is a spherical Eisenstein series with positive terms. It does not depend on $\phi$, and the constant $C$ is uniform when the archimedean component of $\phi$ stays in a bounded set, as the functions $q_R$ do.
\item The integral of $E^+$ over a closed horocycle is its constant term, which is known exactly.
\end{enumerate}
Together these give, for every idele $y$ and every $1<\lambda\le2$,
\begin{equation}\label{chain}
 |\wh_{\Theta_\phi}(a(y))|\le\int_{[N]}|\Theta_\phi(n(v)a(y))|\,dv
 \le C\int_{[N]}E^+(n(v)a(y),\lambda)\,dv
 =C\bigl(|y|^{1+\lambda}+m_F(\lambda)|y|^{1-\lambda}\bigr),
\end{equation}
where $|y|=|y|_\A$ and $m_F$ is a quotient of completed zeta functions with a simple pole at $\lambda=1$. Taking $y=R^{-1}$ and $\lambda=1+1/\log(3X)$ gives \eqref{goal}.


\subsection{The positive Eisenstein series}
Let $K=\prod_vK_v$ be the standard maximal compact subgroup of $G(\A)$. By the Iwasawa decomposition every $g\in G(\A)$ can be written as $g=n(x)a(y)k$ with $k\in K$, and we define the height
\[
 Y(g)=Y(n(x)a(y)k)=|y|_\A .
\]
For $1<\lambda\le2$ let
\begin{equation}\label{Eplus}
 E^+(g,\lambda)=\sum_{\gamma\in B(F)\backslash G(F)}Y(\gamma g)^{1+\lambda} .
\end{equation}
The series converges for $\lambda>1$. It is a function on $[G]$, right invariant under $K$, and all its terms are positive. We need two of its properties. The first is the trivial lower bound by the term $\gamma=1$,
\begin{equation}\label{idterm}
 E^+(g,\lambda)\ge Y(g)^{1+\lambda}.
\end{equation}
The second is the constant term.

\begin{lem}\label{constlem}
For $1<\lambda\le2$ and every idele $y$,
\begin{equation}\label{Epos}
 \int_{[N]} E^+(n(x)a(y),\lambda)\,dx
 = |y|^{1+\lambda}+m_F(\lambda)|y|^{1-\lambda},
 \qquad m_F(\lambda)=\frac{\Lambda_F(\lambda)}{\Lambda_F(1+\lambda)} .
\end{equation}
Here $\Lambda_F$ is the completed Dedekind zeta function of $F$, including the discriminant factor. In particular $m_F(1+\epsilon)\ll_F\epsilon^{-1}$ for $0<\epsilon\le1$.
\end{lem}
\begin{proof}
This is the standard constant-term formula \cite{MW}. By the Bruhat decomposition, $B(F)\backslash G(F)$ is represented by $1$ and by the elements $wn(\xi)$ with $\xi\in F$. The term $\gamma=1$ contributes $|y|^{1+\lambda}$. The remaining terms unfold to $\int_\A Y(wn(x)a(y))^{1+\lambda}dx$. Since $wn(x)a(y)=a(y^{-1})wn(y^{-2}x)$, this integral equals $|y|^{1-\lambda}\int_\A Y(wn(x))^{1+\lambda}dx$, and the last integral is a product of local spherical intertwining integrals, equal to $m_F(\lambda)$ for the self-dual measures. All terms are positive, so the interchanges are justified. The estimate for $m_F(1+\epsilon)$ follows from the simple pole of $\Lambda_F$ at $1$.
\end{proof}

\subsection{The majorization}
A subset of $\Sch(F_\infty^2)$ is called bounded if every Schwartz seminorm is bounded on it. Let $\A_f$ denote the finite adeles.

\begin{prop}[Majorization by a positive Eisenstein series]\label{major}
Let $\phi_f\in\Sch(\A_f^2)$ be fixed and let $\mathcal B$ be a bounded subset of $\Sch(F_\infty^2)$. There is a constant $C=C(F,\phi_f,\mathcal B)$ such that
\[
 |\Theta_{\phi_\infty\otimes\phi_f}(g)|\le C\,E^+(g,\lambda)
\]
for all $\phi_\infty\in\mathcal B$, all $g\in G(\A)$, and all $1<\lambda\le2$.
\end{prop}
\begin{proof}
Write $\phi=\phi_\infty\otimes\phi_f$.

\emph{Step 1: reduction.} For $t>0$ let $a(t)$ denote the element of $G(F_\infty)$ whose component at every archimedean place is $a(t)$, so that $Y(a(t))=t^{n_F}$. By reduction theory there are a constant $c_F>0$, a compact set $\Omega_\infty\subset F_\infty$, and a compact set $\Omega\subset G(\A)$ such that every element of $G(\A)$ is of the form
\begin{equation}\label{siegel}
 \gamma\,n(x)\,a(t)\,\kappa,\qquad\gamma\in G(F),\quad x\in\Omega_\infty,\quad t^{n_F}\ge c_F,\quad\kappa\in\Omega .
\end{equation}
Indeed, the usual Siegel domain consists of the elements $n(x')a(y)k$ with $x'$ in a compact subset of $\A$, $|y|_\A\ge c_F$, and $k\in K$. Multiplying on the left by a diagonal element of $G(F)$, and then by an element of $N(F)$ to bring the unipotent part back into a compact set, we may assume that $y=ty_1$ with $t=|y|_\A^{1/n_F}$ and $y_1$ in a fixed compact set of ideles of norm one, because the group of idele classes of norm one is compact. The finite component of $n(x')$ commutes with $a(t)$, and it is absorbed in $\kappa$ together with $a(y_1)$ and $k$. Both sides of the asserted inequality are left invariant under $G(F)$, and so it suffices to prove it for $g=n(x)a(t)\kappa$ as in \eqref{siegel}. For such $g$ we have $Y(g)\asymp_Ft^{n_F}$.

\emph{Step 2: the theta function is $O(Y^2)$.} Put $\omega(\kappa)\phi=\phi^\kappa_\infty\otimes\phi^\kappa_f$. Since $\Omega$ is compact and $\phi_f$ is fixed by an open subgroup, the functions $\phi^\kappa_f$, $\kappa\in\Omega$, form a finite set. The functions $\phi^\kappa_\infty$, for $\kappa\in\Omega$ and $\phi_\infty\in\mathcal B$, form a bounded subset of $\Sch(F_\infty^2)$. Hence there are a fractional ideal $L$ of $F$, which is a lattice in $F_\infty$, a constant $C$, and for every $B>0$ a constant $C_B$, all independent of $\kappa$ and of $\phi_\infty$, such that $|\phi^\kappa_f|\le C$, the function $\phi^\kappa_f$ vanishes on $F^2$ outside $L^2$, and
\[
 |\phi^\kappa_\infty(u,u')|\le C_B(1+\|u\|)^{-B}(1+\|u'\|)^{-B}\qquad(u,u'\in F_\infty),
\]
where $\|\cdot\|$ is a norm on $F_\infty$. By \eqref{weilN} and \eqref{weilA}, and since $\eta(t)=1$,
\[
 \Theta_\phi(n(x)a(t)\kappa)=t^{2n_F}\sum_{(r,s)\in F^2}\psi_\infty(Q_x(r,s))\,\phi^\kappa_\infty\bigl(t^3r,\,t(s+rx)\bigr)\,\phi^\kappa_f(r,s).
\]
We discard the phase. For $B>n_F$ and $t\ge c_F^{1/n_F}$ the sum $\sum_{s\in L}(1+t\|s+z\|)^{-B}$ is bounded uniformly in $z\in F_\infty$, and $\sum_{r\in L}(1+t^3\|r\|)^{-B}$ is bounded. Summing first over $s$ and then over $r$ we obtain
\begin{equation}\label{thetaY2}
 |\Theta_\phi(g)|\le C_1\,Y(g)^2
\end{equation}
for $g$ as in \eqref{siegel}, with $C_1$ depending only on $F$, $\phi_f$ and $\mathcal B$.

\emph{Step 3: comparison.} By \eqref{idterm}, and since $Y(g)$ is bounded below on the domain \eqref{siegel}, we have $E^+(g,\lambda)\ge Y(g)^{1+\lambda}\gg_FY(g)^2$ there, uniformly for $1<\lambda\le2$. Together with \eqref{thetaY2} this proves the proposition.
\end{proof}

\begin{rem}\label{borderline}
The exponent in \eqref{thetaY2} cannot be improved, since the term $(r,s)=(0,0)$ of $\Theta_\phi$ is $f_\phi$, which is of size $Y^2$ in the cusp by \eqref{weilA}. The Eisenstein series built from $Y^{1+\lambda}$ converges only for $\lambda>1$. Thus $\Theta_\phi$ lies exactly at the boundary of the range in which a convergent positive majorant exists, and this is the reason for the logarithm in \eqref{rough}. In Section~\ref{secmain} the majorant is replaced by a regularized Eisenstein series at $\lambda=1$, which removes the logarithm and produces the main term.
\end{rem}

\subsection{The bound for the first moment}
\begin{thm}[Upper bound for the first moment]\label{upperthm}
Let $H\in C_c^\infty(F_\infty^\times)$. Uniformly in $R$ with $R_v\ge1$ for all $v$,
\[
 \left|\sum_{a\in\OO\setminus\{0\}} t_F(a)H(a/R^3)\right|
 \ll_{F,H} X^{5/6}\log(2X).
\]
\end{thm}
\begin{proof}
The functions $q_R$ of \eqref{varweight}, for all $R$ with $R_v\ge1$, form a bounded subset of $\Sch(F_\infty^2)$. We apply Proposition~\ref{major} with $\phi_f=\one_{\widehat\OO^2}$ and obtain a constant $C=C(F,H)$ with $|\Theta_{q_R\otimes\phi_f}|\le CE^+(\cdot,\lambda)$ for all such $R$. By Lemma~\ref{constlem} and $|R^{-1}|_\A=V^{-1}$, the chain of inequalities \eqref{chain} gives
\[
 |\wh_{\Theta_{q_R\otimes\phi_f}}(a(R^{-1}))|\le C\bigl(V^{-1-\lambda}+m_F(\lambda)V^{\lambda-1}\bigr)
 \qquad(1<\lambda\le2).
\]
Take $\lambda=1+\epsilon$ with $\epsilon=1/\log(3X)$. Then $V^{\epsilon}\le X^\epsilon\le\mathrm e$ and $m_F(1+\epsilon)\ll_F\log(3X)$, so that the right side is $O_{F,H}(\log(2X))$. This is \eqref{goal}. By \eqref{bridge} the first moment is $D_F^{1/2}X^{1/2}V$ times this Whittaker coefficient, and $X^{1/2}V=X^{5/6}$.
\end{proof}


\subsection{Arbitrary cubic polynomials}
The same proof applies to every cubic polynomial. For $P\in\OO[x]$ let $S_{F,P}(a)$ be the sum \eqref{sumdef} formed with $P$.

\begin{cor}[A fixed cubic polynomial]\label{arbitraryP}
Let $P\in\OO[x]$ be a cubic polynomial. Then the bound \eqref{rough} holds for the sums $S_{F,P}(a)/\sqrt{\N a}$ in place of $t_F(a)$, with an implied constant depending also on $P$. With the normalization $S_{F,P}(a)/\N a$ the corresponding bound is $O_{F,H,P}(X^{1/3}\log(2X))$.
\end{cor}
\begin{proof}
Completing the cube over $F$, write $P(x)=A(x+c)^3+B(x+c)+k$ with $A\in\OO$, $A\ne0$, and $c,B,k\in F$. Put $\nu=-B/A$. We change three things in Section~\ref{sectrace}.

First, we use the Fourier coefficient with the character $\psi(\nu v)$ in place of $\psi(3v)$. The proof of Proposition~\ref{geometric} then gives, for $r\ne0$, the orbital integral $\int_\A\phi(r,z)\psi(-(z^3-\nu z)/r)\,dz$. This holds also when $\nu=0$. The terms with $r=0$ are values $\phi(0,s)$.

Second, we use the finite test function $\one_{A^{-1}\widehat\OO}(r)\,\one_{c+\widehat\OO}(z)$ and label the orbits by $r=-a/A$, so that $a$ runs over the nonzero elements of $\OO$. With $z=x+c$ the finite phase is $\psi_f((P(x)-k)/a)$. The coset calculation in the proof of Proposition~\ref{geometric} shows that the finite integral, multiplied by $\psi_f(k/a)=\psi_\infty(-k/a)$, equals $D_F^{-1/2}\,\overline{S_{F,P}(a)}/\N a$.

Third, we use the archimedean test function
\[
 q_{R,P}(b,z)=h(-Ab)\,h_0(z)\,
 \psi_\infty\!\left(\frac{z^3-\nu R^{-2}z}{b}
                    +\frac{k}{AR^3b}\right).
\]
After the dilation \eqref{dilate}, at $b=-a/(AR^3)$ the first part of the phase cancels the archimedean orbital phase, and the second part is $\psi_\infty(-k/a)$, which is the factor required in the previous step. These functions vanish when a component of $b$ is zero, so that the terms with $r=0$ vanish, and they form a bounded subset of $\Sch(F_\infty^2)$.

The resulting analogue of \eqref{bridge} expresses the sum of $\overline{S_{F,P}(a)}(\N a)^{-1/2}H(a/R^3)$ as $X^{1/2}V$ times a constant times a Fourier coefficient of a theta function at $a(R^{-1})$. Proposition~\ref{major} and Lemma~\ref{constlem} apply without change, because the chain \eqref{chain} does not involve the character. This gives \eqref{rough} for the conjugate sums. Applying it to the weight $\overline H$ and conjugating gives the first assertion. Replacing $H(b)$ by $|b|_\infty^{-1/2}H(b)$ and multiplying by $X^{-1/2}$ gives the second.
\end{proof}

\subsection{Uniformity in the level over \texorpdfstring{$\Q$}{Q}}
In this subsection $F=\Q$. For the sieve in Section~\ref{secsieve} we need the upper bound for moduli divisible by a squarefree integer $d$, with an implied constant that does not depend on $d$.

\begin{prop}[Upper bound, uniform in the level]\label{levelprop}
Let $g\in C_c^\infty(0,\infty)$. Uniformly in $X\ge2$ and in squarefree $d$ coprime to $6$,
\begin{equation}\label{unifcoarse}
 \left|\sum_{d\mid n} t(n)g(n/X)\right|\ll_g X^{5/6}\log(2X).
\end{equation}
The same bound holds for the sum restricted to $(n,6)=1$.
\end{prop}

The divisibility condition is imposed through the finite test function. For a prime $p\ge5$ put $\phi_{p,1}=\one_{p\Z_p}\otimes\one_{\Z_p}$, and let
\[
 \phi_d=q_R\otimes\bigotimes_p\phi_p,\qquad
 \phi_p=\phi_{p,1}\ \ (p\mid d),\qquad \phi_p=\one_{\Z_p^2}\ \ (p\nmid6d),
\]
with $R=X^{1/3}$ and with $q_R$ formed from the even weight $H(b)=g(|b|)$ and an even function $h_0$. At $p=2,3$ we take $\phi_p=\one_{\Z_p^2}$, or $\phi_p=\one_{\Z_p^\times}\otimes\one_{\Z_p}$ to impose $(n,6)=1$. In \eqref{unfold} the first coordinate of $\phi_d$ restricts the sum to $d\mid a$, and the proof of Proposition~\ref{bridgeprop} gives
\begin{equation}\label{levelbridge}
 2\sum_{d\mid n}t(n)g(n/X)=X^{5/6}\,\wh_{\Theta_{\phi_d}}(a(R^{-1})).
\end{equation}
Proposition~\ref{major} applies to each $\phi_d$, but its constant depends on the finite test function. We must show that for the functions $\phi_d$ it can be chosen independently of $d$. The first step is to describe the translates of $\phi_{p,1}$ under $K_p=\SL_2(\Z_p)$.

\begin{lem}\label{shear}
Let $p\ge5$. The Iwahori subgroup $I_p=K_0(p)$ of matrices in $K_p$ that are upper triangular modulo $p$ fixes $\phi_{p,1}$. For $k\in K_p$ the function $|\omega_p(k)\phi_{p,1}|$ is one of the $p+1$ functions
\[
 \one_{p\Z_p}(r)\one_{\Z_p}(s),\qquad
 p^{-1}\one_{p^{-1}\Z_p}(r)\one_{\Z_p}(s+tr)\quad(t\in\Z/p).
\]
\end{lem}
\begin{proof}
By \eqref{weilN} the elements $n(v)$ with $v\in\Z_p$ fix $\phi_{p,1}$, and by \eqref{weilA} and Lemma~\ref{etalem} so do the elements $a(y)$ with $y\in\Z_p^\times$. By \eqref{weilW}, where the coefficients $1$ and $3$ are units,
\[
 |\omega_p(w)\phi_{p,1}|=p^{-1}\one_{p^{-1}\Z_p}(r)\one_{\Z_p}(s).
\]
The function $\omega_p(w)\phi_{p,1}$ is fixed by $n(v)$ for $v\in p\Z_p$. Indeed, on its support the shift $s\mapsto s+rv$ preserves $\Z_p$, and the three terms of $Q_v(r,s)$ are integral. Conjugating by $w$, we see that $\phi_{p,1}$ is fixed by the lower triangular unipotent matrices in $I_p$. These three kinds of elements generate $I_p$. The cosets in $K_p/I_p$ are represented by $1$ and by $n(t)w$ with $t\in\Z/p$, and \eqref{weilN} gives the list.
\end{proof}

\begin{lem}\label{levelsiegel}
Let $g=n(x)a(y)k$ with $x\in\R$, with $y$ real and $y\ge c>0$, and with $k\in K$. Then, uniformly in squarefree $d$ coprime to $6$,
\[
 |\Theta_{\phi_d}(g)|\ll_c y^2 .
\]
\end{lem}
\begin{proof}
Write $k=k_\infty k_f$. The finite part of $\omega(g)\phi_d$ is $\bigotimes_p\omega_p(k_p)\phi_p$. Let $e\mid d$ be the product of the primes $p\mid d$ at which $|\omega_p(k_p)\phi_{p,1}|$ is of the second kind in Lemma~\ref{shear}. Then the finite part is bounded in absolute value by $C/e$, and on $\Q^2$ it is supported on the set of $(r,s)$ with
\[
 r\in \frac{d}{Me^2}\,\Z,\qquad s+Tr\in M^{-1}\Z .
\]
Here $C$ and the integer $M$ account for the places $2$ and $3$ and do not depend on $d$, and $T$ is an integer with $T\equiv t_p\pmod p$ for all $p\mid e$, which exists by the Chinese remainder theorem. The archimedean part is $y^2$ times a function of $(y^3r,\,y(s+rx))$ in a bounded subset of $\Sch(\R^2)$. Fix $B>2$. Taking absolute values, the terms of $\Theta_{\phi_d}(g)$ with $r\ne0$ contribute at most
\[
 \frac{C_By^2}{e}
 \sum_{m\ne0}\Bigl(1+\frac{y^3 d|m|}{Me^2}\Bigr)^{-B}\,
 \sup_{\alpha\in\R}\sum_{j\in\Z}\Bigl(1+\frac{y|j+\alpha|}{M}\Bigr)^{-B}
 \ll \frac{y^2}{e}\cdot\frac{e^2}{y^3d}=\frac{e}{d}\,y^{-1}\le y^{-1}.
\]
We used $\sum_{m\ne0}(1+A|m|)^{-B}\ll_BA^{-1}$ for all $A>0$, and that the sum over $j$ is bounded for $y\ge c$. The terms with $r=0$ and $s\ne0$ contribute $O_B(y^{2-B})$, and the term $(r,s)=(0,0)$, which is $f_{\phi_d}(g)$, is $O(y^2)$. Since $y\ge c$, the three contributions are $O_c(y^2)$.
\end{proof}

\begin{proof}[Proof of Proposition~\ref{levelprop}]
Every element of $G(\A)$ is of the form $\gamma n(x)a(y)k$ with $\gamma\in G(\Q)$ and with $x,y,k$ as in Lemma~\ref{levelsiegel}, for a suitable absolute constant $c$. Step 3 of the proof of Proposition~\ref{major} and Lemma~\ref{levelsiegel} therefore give $|\Theta_{\phi_d}|\le CE^+(\cdot,\lambda)$ on $G(\A)$ with a constant $C$ depending only on $g$. The proof of Theorem~\ref{upperthm} now shows that the Whittaker coefficient in \eqref{levelbridge} is $O_g(\log(2X))$.
\end{proof}

Proposition~\ref{levelprop} can be summed over $d$. For fixed $L\ge1$ and $0<\alpha<1$,
\[
 \sum_{\substack{d\le X^\alpha,\ (d,6)=1\\ d\ \mathrm{squarefree}}}L^{\omega(d)}\left|\sum_{d\mid n} t(n)g(n/X)\right|\ll_{g,L,\epsilon}X^{5/6+\alpha+\epsilon},
\]
where $\omega(d)$ is the number of prime factors of $d$. 

\section{The asymptotic formula}\label{secmain}
In this section all $R_v$ are equal to a common value $T\ge2$, so that $V=T^{n_F}$ and $X=T^{3n_F}$. We prove the asymptotic formula \eqref{mainFu} of Theorem~\ref{mainF} and determine the constant $\rho_F$. In Section~\ref{secmajor} an Eisenstein series served as an upper bound for the theta function. Here an Eisenstein series serves as an approximation to it, and its Whittaker coefficient is the main term. The finite test function is fixed throughout the section, and unless stated otherwise it is $\phi_f=\one_{\widehat\OO^2}$.

\subsection{The constant and the statement}
The constant $\rho_F$ is a product of local factors. For a finite place $v$ define, with the self-dual measures,
\begin{align}
 I_v(x)&=\int_{\OO_v^2}\psi_v(-x^3r^2+3x^2rs-3xs^2)\,dr\,ds\qquad(x\in F_v),\nonumber\\
 B_v&=\int_{F_v} I_v(x)\psi_v(3x)\,dx .\label{localB}
\end{align}
This $I_v(x)$ is the integral of $\omega_v(n(x))\one_{\OO_v^2}$ over $F_v^2$, as in Lemma~\ref{etalem}. At a good place \eqref{Igood} applies. The integral of $\psi_v(3x)$ over the shell $|x|_v=q_v^k$ is $-1$ for $k=1$ and $0$ for $k\ge2$, and therefore
\begin{equation}\label{Bgood}
 B_v=1-\eta_v(\varpi)q_v^{-2}\qquad(v\nmid6\mathfrak d).
\end{equation}
In particular the product of the $B_v$ over all finite places converges absolutely. At the remaining places $B_v$ is a finite sum over shells (Lemma~\ref{jacfin}). These factors take into account the conductor of $\psi_v$ at the places dividing $\mathfrak d$.

For an archimedean place $v$ put
\[
 c_v^{\rm Ai}=\int_{F_v}^{\rm osc}\psi_v(z^3)\,dz ,
\]
an oscillatory integral of Airy type, defined as the limit of the integrals against a smooth cutoff that expands to $F_v$. Its values at a real and at a complex place are
\begin{equation}\label{airyc}
 c_{\R}^{\rm Ai}=\frac{\Gamma(1/3)}{\sqrt3(2\pi)^{1/3}},\qquad
 c_{\C}^{\rm Ai}=\frac{(2\pi)^{1/3}\Gamma(1/3)^2}{2\sqrt3\,\pi}
\end{equation}
(Lemma~\ref{airylem}). We define
\begin{equation}\label{rhoF}
 \boxed{\displaystyle\rho_F=D_F^{1/2}\prod_{v\mid\infty}c_v^{\rm Ai}\prod_{v<\infty}B_v.}
\end{equation}

\begin{thm}[Asymptotic formula]\label{asympthm}
Let $H\in C_c^\infty(F_\infty^\times)$. There are constants $\kappa>0$ and $A\ge0$, depending only on $F$, such that for $T\ge2$ and $X=T^{3n_F}$
\[
 \sum_{a\ne0}t_F(a)H(a/T^3)
 =\rho_F X^{5/6}\int_{F_\infty}H(b)|b|_\infty^{-1/6}\,db
  +O_{F,H}\Bigl(X^{5/6}\bigl(T^{-2}\log X+T^{-\kappa}(\log T)^{A}\bigr)\Bigr).
\]
In particular \eqref{mainFu} holds for every $\delta_F<\min(2,\kappa)/(3n_F)$.
\end{thm}

The theorem does not assert that the main term is nonzero. A local factor $B_v$ may vanish, and so may the integral of the weight. For $F=\Q$ the constant is evaluated in Section~\ref{secrational}, and for $F=\Q(\sqrt{-3})$ at the end of this section.

\subsection{Strategy}
By \eqref{bridge} we must evaluate the Whittaker coefficient of $\Theta_{q_R\otimes\phi_f}$ at $a(T^{-1})$. We write it as a sum of three terms.

First we replace $q_R$ by the function obtained from \eqref{varweight} by omitting the linear term $3R^{-2}z$ in the phase,
\begin{equation}\label{qzero}
 q_0(b,z)=h(-b)\,h_0(z)\,\psi_\infty\!\left(\frac{z^3}{b}\right)
 \qquad(b\in F_\infty^\times,\ z\in F_\infty),
\end{equation}
extended by zero when a component of $b$ vanishes. Like $q_R$, it depends on $H$ and on $h_0$, and we regard it as an element of $\Sch(F_\infty^2)$ with $(b,z)$ in the place of $(r,s)$. It does not depend on $T$. The subscript $0$ indicates that the frequency $3R^{-2}=3T^{-2}$ in the phase of $q_R$ is replaced by $0$; thus $q_0$ is the limit of $q_R$ as $T\to\infty$. Since
\[
 q_R(b,z)-q_0(b,z)=h(-b)h_0(z)\,\psi_\infty(z^3/b)\bigl(\psi_\infty(-3T^{-2}z/b)-1\bigr),
\]
the functions $T^2(q_R-q_0)$ form a bounded subset of $\Sch(F_\infty^2)$, and the majorization of Section~\ref{secmajor} bounds the contribution of $q_R-q_0$.

Second, for $\phi=q_0\otimes\phi_f$ we decompose
\begin{equation}\label{decomp}
 \Theta_\phi=E^*_\phi+\Psi_\phi .
\end{equation}
Here $E^*_\phi$ is the Eisenstein series, at the point $\lambda=1$, whose section is the term $f_\phi$ of $\Theta_\phi$. By Remark~\ref{borderline} the function $f_\phi$ carries the growth of $\Theta_\phi$ in the cusp. The Eisenstein series $E^*_\phi$ has the same growth, and the difference $\Psi_\phi$ is square integrable on $[G]$ together with its derivatives (Proposition~\ref{L2prop}).

Third, we take Whittaker coefficients in \eqref{decomp}. The coefficient of $\Psi_\phi$ at $a(T^{-1})$ is $O(T^{-\kappa}(\log T)^A)$, by the effective equidistribution of expanding horocycles (Proposition~\ref{equidprop}). It matters here that $q_0$ is independent of $T$, so that $\Psi_\phi$ is one fixed function. The coefficient of $E^*_\phi$ is a product of local Jacquet integrals (Proposition~\ref{jacprop}). The finite ones are the factors $B_v$. The archimedean one is computed in Lemma~\ref{archjac} and produces the constants $c_v^{\rm Ai}$ and the integral of $H(b)|b|_\infty^{-1/6}$.

\subsection{The Eisenstein series attached to the theta function}
Let $\phi\in\Sch(\A^2)$. By \eqref{weilN} and \eqref{weilA} the function $f=f_\phi$ (see \eqref{deffphi}) satisfies
\[
 f(n(x)a(y)g)=\eta(y)|y|^2f(g).
\]
For a complex number $\lambda$ let $f_\lambda$ be the function on $G(\A)$ with
\[
 f_\lambda(n(x)a(y)k)=\eta(y)|y|^{1+\lambda}f(k)\qquad(k\in K),
\]
so that $f_1=f$. Since $\eta$ is trivial on $F^\times$, the function $f_\lambda$ is left invariant under $B(F)$, and we form the Eisenstein series
\[
 E(g,f_\lambda)=\sum_{\gamma\in B(F)\backslash G(F)}f_\lambda(\gamma g).
\]
It converges for $\Re\lambda>1$ and has a meromorphic continuation in $\lambda$ \cite{MW}. Its constant term is
\begin{equation}\label{constE}
 \int_{[N]}E(n(x)g,f_\lambda)\,dx=f_\lambda(g)+(M(\lambda)f_\lambda)(g),
\end{equation}
where $M(\lambda)$ is the intertwining operator, and the second term transforms on the left by $\eta^{-1}(y)|y|^{1-\lambda}$. If $\eta\ne1$, then $E(g,f_\lambda)$ is regular at $\lambda=1$. If $\eta=1$, that is, if $\mu_3\subset F$, it has at most a simple pole at $\lambda=1$, and the residue is a constant function. We define
\[
 E^*_\phi(g)=\text{the constant coefficient of the Laurent expansion of }E(g,f_\lambda)\text{ at }\lambda=1,
\]
which is the value $E(g,f_1)$ in the regular case, and
\[
 \Psi_\phi=\Theta_\phi-E^*_\phi .
\]
Both $E^*_\phi$ and $\Psi_\phi$ are smooth functions on $[G]$.

\begin{prop}\label{L2prop}
Let $\phi=\phi_\infty\otimes\phi_f$ with $\phi_f$ fixed. Then $R(D)\Psi_\phi\in L^2([G])$ for every element $D$ of the universal enveloping algebra of the Lie algebra of $G(F_\infty)$, acting by right differentiation. The norm of $R(D)\Psi_\phi$ in $L^2([G])$ is bounded by a continuous seminorm of $\phi_\infty\in\Sch(F_\infty^2)$.
\end{prop}
\begin{proof}
It suffices to consider $g=n(x)a(t)\kappa$ in the reduction domain \eqref{siegel}, where $Y(g)\asymp t^{n_F}$ and the invariant measure is comparable to $Y^{-2}\,d^\times Y$ times a measure on a compact set. We compare both $\Theta_\phi$ and $E^*_\phi$ with $f_\phi$ on this domain.

\emph{The theta function.} The function $\Theta_\phi-f_\phi$ is the sum of the terms of $\Theta_\phi$ with $(r,s)\ne(0,0)$. With the notation of Step~2 of the proof of Proposition~\ref{major}, it is bounded by $t^{2n_F}$ times the sum of $|\phi^\kappa_\infty(t^3r,t(s+rx))|$ over the nonzero $(r,s)\in L^2$. For $r\ne0$ we use the decay in the argument $t^3r$, where $\|r\|$ is bounded below on $L\setminus\{0\}$, and the boundedness of the sum over $s$. For $r=0$ we use the decay in the argument $ts$ with $s\ne0$. Hence $\Theta_\phi-f_\phi$ decreases faster than any power of $Y$. The same holds for its right derivatives, since $R(D)\Theta_\phi=\Theta_{\omega(D)\phi}$ and $\omega(D)\phi_\infty$ is again a Schwartz function.

\emph{The Eisenstein series.} The difference between $E(g,f_\lambda)$ and its constant term \eqref{constE} decreases rapidly in the domain \eqref{siegel}, together with its derivatives, and this holds for the Laurent coefficients at $\lambda=1$ as well. The first constant term $f_\lambda$ is regular at $\lambda=1$ with value $f_\phi$. The Laurent constant coefficient of the second constant term, and its derivatives, are $O(1+\log^+Y)$. Indeed $|y|^{1-\lambda}=1$ at $\lambda=1$, and a logarithm appears only if $M(\lambda)$ has a pole.

\emph{Conclusion.} On the domain \eqref{siegel} the function $\Psi_\phi$ and each of its derivatives is the sum of a rapidly decreasing function and a function that is $O(1+\log^+Y)$. Such a function is square integrable for the measure $Y^{-2}\,d^\times Y$ on $Y\ge c_F$. The estimates are continuous in $\phi_\infty$, by the continuity of the Eisenstein series and of its constant term in the smooth section.
\end{proof}

\subsection{Equidistribution of expanding horocycles}
A function $U$ on $[G]$ is said to have fixed level if it is right invariant under a fixed compact open subgroup of $G(\A_f)$. For such a smooth function we write $\|U\|_{H^m}$ for the Sobolev norm of order $m$, defined by the $L^2$ norms of the derivatives $R(D)U$ with $D$ of degree at most $m$ in the enveloping algebra of $G(F_\infty)$.

\begin{prop}[Edwards]\label{equidprop}
Fix a level. There are $\kappa>0$, $A\ge0$ and an integer $m$ such that, for every smooth function $U$ on $[G]$ of this level with $\|U\|_{H^m}<\infty$,
\begin{equation}\label{edwards}
 |\wh_U(a(T^{-1}))|\ll (1+\log T)^A\,T^{-\kappa}\,\|U\|_{H^m}
 \qquad(T\ge2).
\end{equation}
If $F=\Q$ and $U$ is odd under the central element $-I$ of $G(\R)$, one may take $\kappa=1$.
\end{prop}
\begin{proof}
This is the weighted equidistribution theorem for expanding translates of horospheres of Edwards \cite[Thm.~1]{Edwards}. We describe the specialization, in order not to rely on a normalization of global Fourier coefficients.

We may assume that $U$ is orthogonal to the constant functions. Indeed, the Whittaker coefficient of a constant is zero because the character $\psi(3v)$ is nontrivial, and subtracting the mean of $U$ does not increase its Sobolev norm.

By strong approximation, the quotient of $[G]$ by the fixed compact open subgroup is the quotient of $G(F_\infty)$ by an arithmetic lattice. This lattice is irreducible. In the integral over $[N]=F\backslash\A$ that defines $\wh_U$ we choose a compact open subgroup of $\A_f$ on which the level and the character are trivial. Additive strong approximation then identifies the orbit with $F_\infty/L$ for a fractional ideal $L$, or with a finite union of such tori. A smooth partition of unity on this torus lifts the character $\psi_\infty(3v)$ to smooth weights of bounded support on $N(F_\infty)$.

In the notation of \cite{Edwards} we take the one-parameter group $g_t=(a(\mathrm e^{t}))_{v\mid\infty}$ at $t=-\log T$ and the expanding horospherical subgroup $U^+=N(F_\infty)$. The base points are fixed, so that their invariant heights are bounded. The rate $\kappa$ comes from the exponential decay of matrix coefficients on the orthogonal complement of the constants \cite[\S3]{KM}. This includes the case $G(F_\infty)=\SL_2(\C)$.

Let $F=\Q$ and let $U$ be odd. Then all irreducible representations of $\SL_2(\R)$ that occur in the spectral decomposition of $U$ are tempered. The matrix coefficients of tempered representations are $\ll(1+|t|)\mathrm e^{-|t|}$, with the factors of compact type of \cite[Def.~1.1]{Edwards}, and hence one may take $\kappa=1$.
\end{proof}

\subsection{The Whittaker coefficient of the Eisenstein series}
Let $\phi=\bigotimes_v\phi_v$ be factorizable, so that $f_\lambda=\prod_vf_{\lambda,v}$. For $\Re\lambda>1$ the nonzero Fourier coefficients of $E(g,f_\lambda)$ come only from the open Bruhat cell, and unfolding gives $\wh_E(a(y))=\int_\A f_\lambda(wn(x)a(y))\psi(3x)\,dx$. Since $wn(x)a(y)=a(y^{-1})wn(y^{-2}x)$, the change of variables $x\mapsto y^2x$ gives
\begin{equation}\label{jac}
 \wh_E(a(y))=\eta(y)^{-1}|y|^{1-\lambda}
       \int_\A f_\lambda(wn(x))\psi(3y^2x)\,dx
 =\eta(y)^{-1}|y|^{1-\lambda}\prod_v\int_{F_v}f_{\lambda,v}(wn(x))\psi_v(3y_v^2x)\,dx .
\end{equation}
The local integrals are Jacquet integrals.

\begin{prop}\label{jacprop}
Let $\phi=\phi_\infty\otimes\phi_f$ with $\phi_f=\one_{\widehat\OO^2}$, and let $y$ be an archimedean idele. For $x\in F_\infty$ put
\begin{equation}\label{Iarch}
 I_{\phi_\infty}(x)=\int_{F_\infty^2}\bigl(\omega(n(x))\phi_\infty\bigr)(r,s)\,dr\,ds .
\end{equation}
Then
\begin{equation}\label{jacone}
 \wh_{E^*_\phi}(a(y))=\eta(y)^{-1}\Bigl(\prod_{v<\infty}B_v\Bigr)\int_{F_\infty}I_{\phi_\infty}(x)\,\psi_\infty(3y^2x)\,dx .
\end{equation}
\end{prop}
\begin{proof}
We first continue \eqref{jac} to $\lambda=1$. At a good place, $\phi_v=\one_{\OO_v^2}$ is fixed by $K_v$, and $f_{\lambda,v}(wn(x))$ equals $1$ for $x\in\OO_v$ and $\eta_v(\varpi)^kq_v^{-k(1+\lambda)}$ for $|x|_v=q_v^k$ with $k\ge1$. As in \eqref{Bgood}, the local integral is $1-\eta_v(\varpi)q_v^{-(1+\lambda)}$. The product of these factors converges absolutely and uniformly for $\lambda$ near $1$. At each of the finitely many remaining places the local integral is holomorphic near $\lambda=1$: the section satisfies $f_{\lambda,v}(wn(x))=O((1+|x|_v)^{-1-\Re\lambda})$ by its transformation rule on the big cell, and the integral converges absolutely. Hence the right side of \eqref{jac} is holomorphic at $\lambda=1$. If $E(g,f_\lambda)$ has a pole there, its residue is a constant function, whose Whittaker coefficient vanishes. In all cases $\wh_{E^*_\phi}(a(y))$ is the value of the right side of \eqref{jac} at $\lambda=1$. We have not used, and do not claim, that the adelic integral of $|f_1(wn(x))|$ converges.

At $\lambda=1$ we have $f_{1,v}(wn(x))=(\omega_v(wn(x))\phi_v)(0,0)$. By \eqref{origin} this is $c_v$ times the integral of $\omega_v(n(x))\phi_v$ over $F_v^2$, that is, $c_vI_v(x)$ at a finite place. Since $y$ is archimedean, the local integral at a finite place is $c_vB_v$. The archimedean places contribute $\prod_{v\mid\infty}c_v$ times the integral in \eqref{jacone}, first for factorizable $\phi_\infty$ and then for all $\phi_\infty$ by linearity and continuity. Finally $\prod_vc_v=1$.
\end{proof}

Thus the scalars $c_v$ of the Weyl element, which are not known individually at the bad places, cancel from the final formula.

\begin{lem}\label{jacfin}
At every finite place $v$ the function $I_v$ is locally constant, and there are a constant $C_v$ and an integer $k_v$ such that $I_v(x)=C_v\,\eta_v(x)|x|_v^{-2}$ for $|x|_v\ge q_v^{k_v}$. The integral \eqref{localB} converges absolutely, and it is a finite sum over the shells $|x|_v=q_v^k$.
\end{lem}
\begin{proof}
By the matrix identity in the proof of Lemma~\ref{etalem}, $wn(x)=n(-1/x)a(-1/x)\,wn(-1/x)w^{-1}$. For $|x|_v$ large the element $wn(-1/x)w^{-1}$ lies in a compact open subgroup that fixes $\one_{\OO_v^2}$. Hence $c_vI_v(x)=f_{1,v}(wn(x))=\eta_v(-1/x)|x|_v^{-2}f_{1,v}(1)$ for such $x$. Choose $c\ge1$ such that $\eta_v$ is trivial on $1+\varpi^c\OO_v$. For $|x|_v$ large, $\eta_v$ is constant on the coset $x(1+\varpi^c\OO_v)$, while the integral of $\psi_v(3x')$ over this coset is zero. Hence the shells $|x|_v=q_v^k$ with $k$ large do not contribute to \eqref{localB}.
\end{proof}

\begin{lem}\label{airylem}
The constants $c_v^{\rm Ai}$ have the values \eqref{airyc}. For $b\in F_v^\times$,
\[
 \int_{F_v}^{\rm osc}\psi_v(z^3/b)\,dz=c_v^{\rm Ai}\,|b|_v^{1/3}.
\]
\end{lem}
\begin{proof}
At a real place $c_\R^{\rm Ai}$ is twice the real part of $\int_0^\infty\e(z^3)\,dz$. The substitution $t=2\pi z^3$ gives
\[
 \int_0^\infty\e(z^3)\,dz=\frac{1}{3(2\pi)^{1/3}}\int_0^\infty\mathrm e^{it}t^{-2/3}\,dt=\frac{\Gamma(1/3)\,\mathrm e^{i\pi/6}}{3(2\pi)^{1/3}},
\]
and $2\cos(\pi/6)=\sqrt3$. At a complex place $\psi_v(z)=\e(2\Re z)$ and $dz$ is twice Lebesgue measure. In polar coordinates the angular integral is a Bessel function, and
\[
 c_\C^{\rm Ai}=4\pi\int_0^\infty rJ_0(4\pi r^3)\,dr=\frac{(4\pi)^{1/3}}{3}\int_0^\infty t^{-1/3}J_0(t)\,dt
 =\frac{(2\pi)^{1/3}}{3}\,\frac{\Gamma(1/3)}{\Gamma(2/3)},
\]
by the substitution $t=4\pi r^3$ and the Mellin transform of $J_0$. The reflection formula $\Gamma(1/3)\Gamma(2/3)=2\pi/\sqrt3$ gives \eqref{airyc}. The last assertion follows from the substitution $z\mapsto\beta z$ with $\beta^3=b$. At a real place with $b<0$ we use in addition that $c_\R^{\rm Ai}$ is real.
\end{proof}

\begin{lem}[The archimedean Jacquet integral]\label{archjac}
Let $q_0$ be the function \eqref{qzero}, written in the coordinates $(r,s)$ as $q_0(r,s)=h(-r)h_0(s)\psi_\infty(s^3/r)$, and let $I_{q_0}$ be the function \eqref{Iarch} for $\phi_\infty=q_0$, that is,
\[
 I_{q_0}(x)=\int_{F_\infty^2}\bigl(\omega(n(x))q_0\bigr)(r,s)\,dr\,ds\qquad(x\in F_\infty).
\]
Then $I_{q_0}$ is rapidly decreasing on $F_\infty$, and
\begin{equation}\label{archmain}
 \int_{F_\infty} I_{q_0}(x)\,dx
 =\Bigl(\prod_{v\mid\infty}c_v^{\rm Ai}\Bigr)\int_{F_\infty}H(b)|b|_\infty^{-1/6}\,db .
\end{equation}
Moreover, for $T\ge1$,
\begin{equation}\label{archfreq}
 \int_{F_\infty} I_{q_0}(x)\,\psi_\infty(3T^{-2}x)\,dx=\int_{F_\infty} I_{q_0}(x)\,dx+O_{F,H}(T^{-2}).
\end{equation}
\end{lem}
\begin{proof}
By \eqref{weilN} and the substitution $s\mapsto s-rx$, as in the proof of Lemma~\ref{etalem},
\[
 I_{q_0}(x)=\int_{F_\infty^2}q_0(r,s)\,\psi_\infty\Bigl(-\frac{s^3-(s-rx)^3}{r}\Bigr)dr\,ds
 =\int_{F_\infty^2}h(-r)h_0(s)\,\psi_\infty\Bigl(\frac{(s-rx)^3}{r}\Bigr)dr\,ds .
\]
The phase $s^3/r$ of $q_0$ has cancelled the term $-s^3/r$. This is the reason for the cubic phase in \eqref{varweight}.

\emph{Decay.} On the support of the integrand, $r$ lies in a compact subset of $F_\infty^\times$ and $s$ in a compact set. At each place the derivative of the phase $(s-rx)^3/r$ with respect to $r_v$ is $-(s-rx)^2(2rx+s)/r^2$, which has size $\asymp|x_v|_{\rm eucl}^3$ when $|x_v|_{\rm eucl}$ is large. Repeated integration by parts in $r_v$ shows that $I_{q_0}$ and its derivatives are rapidly decreasing.

\emph{The integral.} We integrate over $x$ first and substitute $z=s-rx$, so that $dx=|r|_\infty^{-1}dz$. By Lemma~\ref{airylem},
\[
 \int_{F_\infty}^{\rm osc}\psi_\infty\Bigl(\frac{(s-rx)^3}{r}\Bigr)dx=|r|_\infty^{-1}\prod_{v\mid\infty}c_v^{\rm Ai}|r_v|_v^{1/3}
 =\Bigl(\prod_{v\mid\infty}c_v^{\rm Ai}\Bigr)|r|_\infty^{-2/3}.
\]
The interchange of the integrations is justified by inserting a compact cutoff in each $x_v$ and passing to the limit. The limit is uniform on the support in $(r,s)$, by integration by parts in $z_v$ away from the stationary point $z_v=0$. Since $\int h_0=1$ and $h(-r)=|r|_\infty^{1/2}H(-r)$, we obtain
\[
 \int_{F_\infty} I_{q_0}(x)\,dx=\Bigl(\prod_{v\mid\infty}c_v^{\rm Ai}\Bigr)\int_{F_\infty}H(-r)|r|_\infty^{-1/6}\,dr ,
\]
which is \eqref{archmain}.

\emph{The frequency.} Since $|\psi_\infty(3T^{-2}x)-1|\ll T^{-2}\|x\|$ and $I_{q_0}$ is rapidly decreasing, \eqref{archfreq} follows.
\end{proof}

\subsection{Proof of Theorem~\ref{asympthm}}
Let $\phi_f=\one_{\widehat\OO^2}$. By \eqref{bridge} and \eqref{decomp}, and since $D_F^{1/2}X^{1/2}V=D_F^{1/2}X^{5/6}$,
\begin{equation}\label{threeterms}
 \sum_{a\ne0}t_F(a)H(a/T^3)=D_F^{1/2}X^{5/6}\Bigl(\wh_{\Theta_{(q_R-q_0)\otimes\phi_f}}+\wh_{E^*_{q_0\otimes\phi_f}}+\wh_{\Psi_{q_0\otimes\phi_f}}\Bigr)(a(T^{-1})).
\end{equation}

\emph{The first term.} As noted after \eqref{qzero}, the functions $T^2(q_R-q_0)$, $T\ge1$, form a bounded subset of $\Sch(F_\infty^2)$. By Proposition~\ref{major} and the proof of Theorem~\ref{upperthm}, the first term in \eqref{threeterms} is $O_{F,H}(T^{-2}\log(2X))$.

\emph{The second term.} By Proposition~\ref{jacprop} with $y=T^{-1}$, for which $\eta(y)=1$, and by Lemma~\ref{archjac},
\[
 \wh_{E^*_{q_0\otimes\phi_f}}(a(T^{-1}))=\Bigl(\prod_{v<\infty}B_v\Bigr)\Bigl(\prod_{v\mid\infty}c_v^{\rm Ai}\Bigr)\int_{F_\infty}H(b)|b|_\infty^{-1/6}\,db+O_{F,H}(T^{-2}).
\]
Multiplied by $D_F^{1/2}X^{5/6}$, this is the main term with the constant \eqref{rhoF}.

\emph{The third term.} The function $\Psi_{q_0\otimes\phi_f}$ does not depend on $T$. It is right invariant under $K_f$, and its Sobolev norms are finite by Proposition~\ref{L2prop}. By Proposition~\ref{equidprop} the third term is $O_{F,H}(T^{-\kappa}(1+\log T)^A)$.

This proves the theorem. Since $T=X^{1/(3n_F)}$, the error term is $O(X^{5/6-\delta})$ for every $\delta<\min(2,\kappa)/(3n_F)$.\qed


\subsection{Example: the Eisenstein field}
The constant $\rho_F$ in \eqref{rhoF} is explicit at the good places by \eqref{Bgood}, but at the places dividing $6\mathfrak d$ the factor $B_v$ has to be computed from its definition \eqref{localB}. In this subsection we carry out this computation for $F=\Q(\sqrt{-3})$. We do so for two reasons. First, this is the field over which the first moment was studied before \cite{LP,Louvel}, and the computation gives the main term of Theorem~\ref{asympthm} for this field explicitly. Second, it illustrates the features of $\rho_F$ that do not occur over $\Q$: a complex place, a place where the different is nontrivial, so that $\psi_v$ is not of conductor $\OO_v$, and the case $\eta=1$, in which the Eisenstein series in Section~\ref{secmain} has a pole at $\lambda=1$.

We use the radial weight $H(b)=g(|b|_{\C})$ with $g\in C_c^\infty(0,\infty)$. In polar coordinates
\[
 \int_\C H(b)|b|_{\C}^{-1/6}\,db=2\pi\,\widetilde g(5/6).
\]

\begin{prop}\label{eisprop}
Let $F=\Q(\sqrt{-3})$ and $H(b)=g(|b|_\C)$ as above. Then the main term of Theorem~\ref{asympthm}, in which $a$ runs over all nonzero elements of $\OO$, is $2\pi\rho_F\,\widetilde g(5/6)X^{5/6}$ with
\begin{equation}\label{einsteinexample}
 2\pi\rho_F=\frac{25}{108}\,\frac{\sqrt3\,(2\pi)^{1/3}\Gamma(1/3)^2}{\zeta_F(2)}
  =4.13\ldots .
\end{equation}
\end{prop}

The rest of this subsection is the proof. By \eqref{rhoF},
\[
 2\pi\rho_F=2\pi\,D_F^{1/2}\,c_\C^{\rm Ai}\prod_{v<\infty}B_v ,\qquad D_F=3 .
\]
Here $\eta=1$, since $\mu_3\subset F$. By \eqref{Bgood} the places not dividing $6$ contribute $B_v=1-q_v^{-2}$. We compute the factors at the two remaining places. The place over $3$ is ramified, and there the different changes the character $\psi_v$.

\emph{The place over $3$.} We first normalize the additive measure by $\vol(\OO_v)=1$ and write $\varpi=\sqrt{-3}$, so that $q_v=3$. The character $\psi_v$ is trivial on $\varpi^{-1}\OO_v$, and hence $\psi_v(z)=\psi_0(\varpi z)$ for a character $\psi_0$ that is trivial on $\OO_v$ but not on $\varpi^{-1}\OO_v$. Let $|x|_v=3^k$ with $k\ge1$. Completing the square as in Lemma~\ref{etalem} gives a product of two Gauss integrals with respect to $\psi_0$, of conductor exponents $3k-1$ and $k-3$. An integral with nonpositive exponent equals $1$. We obtain the following values.
\begin{itemize}
\item For $k=1$ the exponents are $2$ and $-2$, and $I_v(x)=1/3$.
\item For $k=2$ the exponents are $5$ and $-1$, and $I_v(x)$ is a constant times the nontrivial quadratic character of the leading unit of $x$.
\item For $k\ge3$ one has $I_v(x)=9\cdot3^{-2k}$. When the two exponents are odd, the two signs cancel because $-3$ is a square in $F_v$.
\end{itemize}
The character $\psi_v(3x)$ is trivial for $k\le3$. Its integral over the shell is $-27$ for $k=4$ and $0$ for $k\ge5$. The shell $|x|_v=3^k$ has volume $2\cdot3^{k-1}$. Including the contribution $1$ of $x\in\OO_v$, the integral \eqref{localB} in these measures is
\[
 1+\frac23+0+\frac29-\frac1{27}=\frac{50}{27}.
\]
Each of the three additive measures in \eqref{localB} is multiplied by $3^{-1/2}$ when we return to the self-dual measure, and so $B_v=3^{-3/2}\cdot50/27$.

\emph{The place over $2$.} The prime $2$ is inert, and $q_v=4$. Let $|x|_v>1$. In $I_v(x)$ we substitute $u=xr$, with Jacobian $|x|_v^{-1}$. The phase becomes $-x(u^2-3us+3s^2)$. For $|u|_v>1$ the integral over $s$ vanishes: the coefficient of the linear term has absolute value $|xu|_v>|x|_v$, and a translation of $s$ of size $q_v/|xu|_v$ changes the linear term by a nontrivial character while the quadratic term changes by an integer. For $u,s\in\OO_v$ the form $u^2-3us+3s^2$ is a product of two linear forms with integral coefficients and unit determinant, because their slopes differ by $\sqrt{-3}$. The integral of the resulting product phase over $\OO_v^2$ equals $|x|_v^{-1}$ by orthogonality of characters. Thus $I_v(x)=|x|_v^{-2}$ for $|x|_v>1$, and $B_v=1-q_v^{-2}$ as at the good places.

\emph{Conclusion.} The product of the factors $1-q_v^{-2}$ over the places not dividing $3$ is $(1-3^{-2})^{-1}\zeta_F(2)^{-1}$. Hence
\[
 2\pi\rho_F
 =2\pi\cdot\sqrt3\cdot c_\C^{\rm Ai}\cdot3^{-3/2}\,\frac{50}{27}\cdot
      \frac{1}{(1-3^{-2})\,\zeta_F(2)},
\]
and inserting the value \eqref{airyc} of $c_\C^{\rm Ai}$ gives \eqref{einsteinexample}. This proves Proposition~\ref{eisprop}.

In \cite{LP,Louvel} the moduli are restricted to $a\equiv1\pmod3$, which selects one generator of each ideal prime to $3$. The constant in \eqref{einsteinexample} refers instead to all generators, and a comparison with the constant of \cite{LP} requires converting between the two normalizations, which we do not carry out here.

\section{The rational case}\label{secrational}
In this section $F=\Q$, and we prove Theorem~\ref{mainQ}. For $F=\Q$ and an even weight, Theorem~\ref{asympthm} already gives an asymptotic formula for the first moment, but it leaves three things open. The constant $\rho_\Q$ is defined by the product \eqref{rhoF}, whose factors at $2$ and $3$ are not evaluated. The error term involves the unspecified exponent $\kappa$ of Proposition~\ref{equidprop}. And only the finite test function $\one_{\widehat\Z^2}$ is treated, so that all moduli are counted. Formula \eqref{Qlevel} is the more explicit version: the constant is evaluated, the error term is $X^{1/2+\epsilon}$, and the moduli are restricted to the multiples of a squarefree integer $d$, which multiplies the main term by $f(d)$.

The section is organized accordingly. Section~\ref{secparity} shows that one may take $\kappa=1$. Section~\ref{seclocalQ} computes the local factors at $2$, at $3$ and at the primes dividing $d$, which gives $\rho_\Q$ and $f(d)$. Section~\ref{secQproof} combines these with the proof of Theorem~\ref{asympthm} to prove \eqref{Qlevel}. The Dirichlet series is treated in Section~\ref{secDir}, and Section~\ref{numcheck} reports a numerical check.

Throughout, $g\in C_c^\infty(0,\infty)$, the weight is $H(b)=g(|b|)$, the function $h_0$ is even, and $T=R=X^{1/3}$. The integer $d$ is squarefree and coprime to $6$, and $\phi_d=q_R\otimes\bigotimes_p\phi_p$ is the test function of Section~\ref{secmajor}, with $\phi_p=\phi_{p,1}=\one_{p\Z_p}\otimes\one_{\Z_p}$ for $p\mid d$ and $\phi_p=\one_{\Z_p^2}$ otherwise. Recall from \eqref{levelbridge} that
\begin{equation}\label{levelbridge2}
 2\sum_{d\mid n}t(n)g(n/X)=X^{5/6}\,\wh_{\Theta_{\phi_d}}(a(T^{-1})).
\end{equation}

\subsection{Parity}\label{secparity}
With these choices the archimedean test functions $q_R$ and $q_0$ are even, that is, invariant under $(r,s)\mapsto(-r,-s)$. The central element $-I=a(-1)$ of $G(\R)$ acts by \eqref{weilA} as $\phi\mapsto\eta_\infty(-1)\phi(-r,-s)$, and $\eta_\infty(-1)=(-1,-3)_\R=-1$. Hence, for $\phi=q\otimes\phi_f$ with $q$ even, the functions $\Theta_\phi$, $f_\phi$, $E^*_\phi$ and $\Psi_\phi$ are odd under right translation by $-I\in G(\R)$. This is consistent with their invariance under the rational element $-I\in G(\Q)$, because the finite components contribute the sign $\prod_p\eta_p(-1)=-1$.

By Proposition~\ref{equidprop} we may therefore take $\kappa=1$ for $U=\Psi_\phi$.

\subsection{The local factors}\label{seclocalQ}
For a test function $\phi_p\in\Sch(\Q_p^2)$ put
\[
 I_{\phi_p}(x)=\int_{\Q_p^2}\bigl(\omega_p(n(x))\phi_p\bigr)(r,s)\,dr\,ds,\qquad
 B(\phi_p)=\int_{\Q_p}I_{\phi_p}(x)\,\psi_p(3x)\,dx ,
\]
so that $I_{\phi_p}=I_p$ and $B(\phi_p)=B_p$ in the notation \eqref{localB} when $\phi_p=\one_{\Z_p^2}$. As in Lemma~\ref{etalem},
\begin{equation}\label{Iphase}
 I_{\phi_p}(x)=\int_{\Q_p^2}\phi_p(r,s)\,\psi_p\bigl(-x^3r^2+3x^2rs-3xs^2\bigr)\,dr\,ds .
\end{equation}
For $x\in\Z_p$ this is the integral of $\phi_p$. Recall that $\chi=\chi_{-3}$, so that $\chi(p)=(\frac{-3}{p})$ for $p\ge5$ and $\chi(2)=-1$.

\begin{lem}\label{localQ}
The functions $I_{\phi_p}$ and the numbers $B(\phi_p)$ have the following values, where $|x|_p=p^k$.
\[
\begin{array}{l|c|c|c}
 p\text{ and }\phi_p & I_{\phi_p}(x),\ k\le0 & I_{\phi_p}(x),\ k\ge1 & B(\phi_p) \\ \hline
 p\ge5,\ \one_{\Z_p^2} & 1 & \chi(p)^k p^{-2k} & 1-\chi(p)p^{-2}\rule{0pt}{2.6ex}\\[0.5ex]
 p\ge5,\ \phi_{p,1} & p^{-1} & \chi(p)^k p^{-2k} & p^{-1}-\chi(p)p^{-2}\\[0.5ex]
 p=2,\ \one_{\Z_2^2} & 1 & (-1)^k 2^{-2k}& 5/4\\[0.5ex]
 p=3,\ \one_{\Z_3^2} & 1 & i\sqrt3\,\bigl(\frac{\varepsilon}{3}\bigr)3^{-2k}\ \ (x=\varepsilon/3^k,\ \varepsilon\in\Z_3^\times) &10/9
\end{array}
\]
\end{lem}
\begin{proof}
In each case we first compute $I_{\phi_p}(x)$ for $k\ge1$ and then integrate over the shells $|x|_p=p^k$. The integral of $\psi_p(3x)$ over the shell is $-1$ for $k=1$ and $0$ for $k\ge2$ when $p\ne3$.

\emph{The first row} is Lemma~\ref{etalem} and \eqref{Bgood}.

\emph{The second row.} For $k\ge1$ and $s\in\Z_p$ we have $3s/(2x)\in p\Z_p$, so that the completion of the square in the proof of Lemma~\ref{etalem} preserves the domain $r\in p\Z_p$. The integral over $r$ becomes $\int_{p\Z_p}\psi_p(-x^3r^2)\,dr=p^{-1}G(-x^3p^2)$. Compared with $G(-x^3)$, the conductor exponent has decreased from $3k$ to $3k-2$, which has the same parity, and the leading unit is unchanged. Hence $p^{-1}G(-x^3p^2)=G(-x^3)$, and $I_{\phi_{p,1}}(x)=I_p(x)$ for $k\ge1$. For $x\in\Z_p$ the value is the volume $p^{-1}$ of $p\Z_p\times\Z_p$. Therefore $B(\phi_{p,1})=p^{-1}-\chi(p)p^{-2}$.

\emph{The prime $2$.} For $k\ge1$ the element $3s/(2x)$ is integral, and the completion of the square gives $I_2(x)=G(-x^3)G(-3x/4)$ as before. With $x=\varepsilon/2^k$ the two Gauss integrals have conductor exponents $3k$ and $k+2$ and odd leading units $-\varepsilon^3$ and $-3\varepsilon$. For an odd unit $u$ and $m\ge2$,
\[
 G(2^{-m}u)=2^{-m/2}(1+i^{-u})\quad(m\text{ even}),\qquad
 G(2^{-m}u)=2^{-(m-1)/2}\,\e(-u/8)\quad(m\text{ odd}),
\]
by the evaluation of the quadratic Gauss sums modulo powers of $2$. For even $k$ the product of the two factors $1+i^{\varepsilon^3}$ and $1+i^{3\varepsilon}$ is $2$, and $I_2(x)=2^{-2k}$. For odd $k$ we use $\varepsilon^3+3\varepsilon\equiv4\pmod 8$ and obtain $I_2(x)=2^{-2k}\e(1/2)=-2^{-2k}$. Only the shell $k=1$ contributes to $B_2$, and $B_2=1+1/4$.

\emph{The prime $3$.} Again $I_3(x)=G(-x^3)G(-3x/4)$ for $k\ge1$. With $x=\varepsilon/3^k$ the conductor exponents are $3k$ and $k-1$, which have opposite parity. Exactly one of the two Gauss integrals therefore carries the normalized Gauss sum $\gamma_3=3^{-1/2}\sum_{z\bmod3}\e(-z^2/3)=-i$, together with the quadratic character of its leading unit, which is $-\varepsilon^3$ or $-\varepsilon/4$. In both cases this character is $-(\frac{\varepsilon}{3})$, and the absolute value is $3^{-(4k-1)/2}$. This gives the value of $I_3$ in the table. On the shell $|x|_3=3^k$ the character $\psi_3(3x)=\psi_3(\varepsilon/3^{k-1})$ is trivial for $k=1$, and its product with $(\frac{\varepsilon}{3})$ has integral zero unless $k=2$. For $k=2$,
\[
 \int_{\Z_3^\times}\Bigl(\frac{\varepsilon}{3}\Bigr)\psi_3(\varepsilon/3)\,d\varepsilon=\frac13\bigl(\e(-1/3)-\e(-2/3)\bigr)=-\frac{i}{\sqrt3},
\]
and the shell contributes $9\cdot3^{-4}\cdot i\sqrt3\cdot(-i/\sqrt3)=1/9$. Hence $B_3=1+1/9$. The sign of the character in the Whittaker coefficient matters in this computation.
\end{proof}

By \eqref{rhoF}, \eqref{airyc} and Lemma~\ref{localQ},
\begin{equation}\label{rhoQ}
 \rho_\Q=c_\R^{\rm Ai}\cdot\frac54\cdot\frac{10}{9}\prod_{p\ge5}\bigl(1-\chi(p)p^{-2}\bigr)
 =\frac{10\,\Gamma(1/3)}{9\sqrt3\,(2\pi)^{1/3}L(2,\chi)}=1.1920116250\ldots ,
\end{equation}
since $5/4=1-\chi(2)2^{-2}$ and the Euler product of $L(2,\chi)$ has no factor at $3$. Moreover, for $p\ge5$,
\begin{equation}\label{fratio}
 \frac{B(\phi_{p,1})}{B(\one_{\Z_p^2})}=\frac{p^{-1}-\chi(p)p^{-2}}{1-\chi(p)p^{-2}}=\frac{p-\chi(p)}{p^2-\chi(p)}=f(p).
\end{equation}

\subsection{Proof of the asymptotic formula at level \texorpdfstring{$d$}{d}}\label{secQproof}
We now prove \eqref{Qlevel}. The argument is the proof of Theorem~\ref{asympthm}, with three changes: the finite test function is $\phi_f=\bigotimes_p\phi_p$, the finite part of $\phi_d$, in place of $\one_{\widehat\Z^2}$; the local factors are evaluated by Lemma~\ref{localQ}; and Section~\ref{secparity} gives $\kappa=1$. The integer $d$ is fixed, and the implied constants below may depend on it. As in \eqref{threeterms}, the Whittaker coefficient in \eqref{levelbridge2} is the sum of three terms, which we treat in turn.

The contribution of $q_R-q_0$ is $O(T^{-2}\log X)$, by Proposition~\ref{major} for the fixed finite test function $\phi_f$.

The contribution of the Eisenstein series is given by the proof of Proposition~\ref{jacprop}, which applies to every factorizable finite test function. The local Jacquet integral at $p$ is $c_pB(\phi_p)$, and $\prod_vc_v=1$. By Lemma~\ref{archjac}, and since $\int_\R H(b)|b|^{-1/6}\,db=2\widetilde g(5/6)$, this contribution is
\[
 \Bigl(\prod_pB(\phi_p)\Bigr)c_\R^{\rm Ai}\cdot2\widetilde g(5/6)+O(T^{-2})
 =2\rho_\Q f(d)\,\widetilde g(5/6)+O(T^{-2}),
\]
by \eqref{rhoQ} and \eqref{fratio}.

The contribution of $\Psi_{q_0\otimes\phi_f}$ is $O(T^{-1}(\log T)^A)$, by Propositions~\ref{L2prop} and \ref{equidprop} with $\kappa=1$.

Since $T=X^{1/3}$, the three error terms are $O(X^{-1/3}(\log X)^A)$. Inserting this in \eqref{levelbridge2} and dividing by $2$ gives
\[
 \sum_{d\mid n}t(n)g(n/X)=\rho_\Q f(d)\,\widetilde g(5/6)X^{5/6}+O_{g,d}\bigl(X^{1/2}(\log X)^A\bigr),
\]
which is \eqref{Qlevel}. The factor $2$ on both sides of this computation reflects the two signs of the modulus.

For the next subsection we note that the implied constant depends on $g$ only through finitely many of the norms $\sup|g^{(j)}|$ and through a compact subset of $(0,\infty)$ containing the support of $g$. This follows from the continuity statements in Propositions~\ref{major} and \ref{L2prop}. The same then holds for complex-valued $g$.

\subsection{The Dirichlet series}\label{secDir}
We use \eqref{Qlevel} with $d=1$. Applied to the function $g(v)v^{1/2}$ it reads
\begin{equation}\label{Ssmooth}
 \sum_{n\ge1}S(n)g(n/X)=\rho_\Q\,\widetilde g(4/3)X^{4/3}+O_{g,\epsilon}(X^{1+\epsilon}),
\end{equation}
and applied to $g(v)v^{-1/2}$ it gives $\sum_{n\ge1}S(n)n^{-1}g(n/X)=\rho_\Q\,\widetilde g(1/3)X^{1/3}+O_{g,\epsilon}(X^{\epsilon})$.

By \eqref{pointwise} we have $S(n)\ll_\epsilon n^{1/2+\epsilon}$, and the series $Z(w)=\sum_{n\ge1}S(n)n^{-w}$ converges absolutely for $\Re w>3/2$. Choose $g\in C_c^\infty(0,\infty)$ with $\sum_{j\in\Z}g(2^{-j}v)=1$ for all $v>0$. Then, for $\Re w>3/2$,
\[
 Z(w)=\sum_{j\in\Z}Z_j(w),\qquad Z_j(w)=\sum_{n\ge1}S(n)n^{-w}g(n/2^j)=2^{-jw}\sum_{n\ge1}S(n)\,g_w(n/2^j),
\]
where $g_w(v)=g(v)v^{-w}$. Each $Z_j$ is a finite sum and hence entire, and $Z_j=0$ when $j$ is sufficiently negative. For $j\ge1$ we apply \eqref{Ssmooth} to $g_w$ with $X=2^j$. Since $\widetilde{g_w}(4/3)=\widetilde g(4/3-w)$,
\[
 Z_j(w)=\rho_\Q\,\widetilde g(4/3-w)\,2^{j(4/3-w)}+O_{w,\epsilon}\bigl(2^{j(1-\Re w+\epsilon)}\bigr).
\]
The implied constant is bounded for $w$ in a compact set, by the remark at the end of the previous subsection. The differences between $Z_j(w)$ and the main terms are holomorphic, and their sum over $j\ge1$ converges locally uniformly for $\Re w>1$. For $\Re w>4/3$ the main terms sum to a geometric series. Hence
\[
 Z(w)=\rho_\Q\,\frac{\widetilde g(4/3-w)\,2^{4/3-w}}{1-2^{4/3-w}}+(\text{a function holomorphic in }\Re w>1),
\]
first for $\Re w>3/2$. This gives the meromorphic continuation of $Z$ to $\Re w>1$, since $\widetilde g$ is entire.

The possible poles are at the points $w_k=4/3+2\pi ik/\log2$ with $k\in\Z$, where the denominator has a simple zero with derivative $\log2$. The residue at $w_k$ is $\rho_\Q\,\widetilde g(-2\pi ik/\log2)/\log2$. Now the numbers $\widetilde g(2\pi ik/\log2)/\log2$, $k\in\Z$, are the Fourier coefficients of the function $u\mapsto\sum_jg(2^{-j}\mathrm e^u)$, which has period $\log2$ and is identically $1$. Therefore $\widetilde g(0)=\log2$ and $\widetilde g(2\pi ik/\log2)=0$ for $k\ne0$. The only pole in $\Re w>1$ is at $w=4/3$. It is simple, with residue $\rho_\Q$. This completes the proof of Theorem~\ref{mainQ}.

\subsection{A numerical check}\label{numcheck}
The constant $\rho_\Q$ and the factor $f(d)$ depend on several normalizations: the measures, the sign of the Whittaker character, and the local factors at $2$ and $3$. We therefore include an independent numerical check. Take
\[
 g(v)=\exp\Bigl(-\frac{1}{(v-1)(2-v)}\Bigr)\quad(1<v<2),\qquad g(v)=0\ \text{ otherwise},
\]
for which $\widetilde g(5/6)\approx0.006576$, and write $M_d(X)=\sum_{d\mid n}t(n)g(n/X)$. We computed $S(n)$ for all $n\le150000$ from the twisted multiplicativity \eqref{crt}: for each prime power $q$ exactly dividing $n$, the local factor is the sum $S_\Q(b;q)$ with $b\equiv(n/q)^{-1}\pmod q$, and these sums are the Fourier coefficients of the histogram of $P(x)$ modulo $q$.
\[
\begin{array}{rcc}
\toprule
 X & M_1(X)/(X^{5/6}\,\widetilde g(5/6)) & M_5(X)/M_1(X)\\
\midrule
30000&1.17677&0.18473\\
45000&1.18738&0.23222\\
60000&1.18132&0.24663\\
75000&1.20180&0.24846\\
\midrule
\text{limit from \eqref{Qlevel}} &\rho_\Q=1.19201\ldots&f(5)=3/13=0.23077\ldots\\
\bottomrule
\end{array}
\]
The entries are computed from the definition of $S(n)$, and no parameter is fitted. The deviations from the limits are of the size allowed by the error term in \eqref{Qlevel}, whose relative size is $X^{-1/3+\epsilon}$ for $d=1$, a few percent in this range. For $d=5$ the main term is smaller by the factor $f(5)$, and the relative deviations are correspondingly larger.

\section{A lower bound for the absolute first moment}\label{secabs}
The preceding sections bound the signed first moment from above. This section bounds the absolute first moment from below. Both are needed for the sign theorems, for the following reason.

\subsection{Why an absolute moment is needed}
Let $H\ge0$ be a weight as in Theorem~\ref{mainF}, with $R_v=X^{1/(3n_F)}$ for all $v$, and put
\[
 \Sigma^{\pm}=\sum_{a\ne0}\max(\pm t_F(a),0)\,H(a/R^3).
\]
These are the contributions of the moduli with $t_F(a)>0$ and with $t_F(a)<0$. They satisfy
\begin{equation}\label{plusminus}
 \Sigma^++\Sigma^-=\sum_{a\ne0}|t_F(a)|\,H(a/R^3),\qquad
 \Sigma^+-\Sigma^-=\sum_{a\ne0}t_F(a)\,H(a/R^3).
\end{equation}
Theorem~\ref{upperthm} shows that the difference is $O(X^{5/6}\log X)$. By itself this says nothing about signs: it would also hold if $t_F(a)$ were very small for almost all $a$, or if all values had the same sign and were small on average. The asymptotic formula of Theorem~\ref{asympthm} shows at best that values of one sign occur. To conclude that both $\Sigma^+$ and $\Sigma^-$ are large, we must know that their sum is large, that is, we need a lower bound for the absolute first moment that exceeds $X^{5/6}\log X$. If
\[
 \sum_{a\ne0}|t_F(a)|\,H(a/R^3)\gg\frac{X}{\log X},
\]
then \eqref{plusminus} gives $\Sigma^\pm\gg X/\log X$ for both signs. The box contains $\asymp X$ moduli and $t_F(a)\ll(\N a)^\epsilon$, so that a lower bound of this size is close to the largest possible.

Since the terms $|t_F(a)|H(a/R^3)$ are nonnegative, it suffices to prove the lower bound on a convenient subset of the moduli. We use products of three prime elements. Theorem~\ref{absthm} is the result. It is used twice: in the proof of Theorem~\ref{signF} at the end of this section, and as the starting point \eqref{absrough} of the sieve argument for Theorem~\ref{signthm}.

\subsection{The moduli and the statement}
Fix a nonzero function $g\ge0$ in $C_c^\infty(1,2)$. We use only prime ideals $\mathfrak p$ of $\OO$ that are principal, unramified and of degree one, with residue characteristic $p=\N\mathfrak p\ge7$. For each such ideal we choose, once and for all, a generator $\pi$ that is balanced:
\begin{equation}\label{balancepi}
 c_F\,p^{1/n_F}\le |\pi_v|_{\rm eucl}\le C_F\,p^{1/n_F}\qquad(v\mid\infty),
\end{equation}
with constants $0<c_F<C_F$ depending only on $F$. Such a generator exists by Dirichlet's unit theorem: the vector $(\log|\pi_v|_{\rm eucl}-(\log p)/n_F)_{v\mid\infty}$ can be moved into a bounded set by multiplying $\pi$ by a unit. For $F=\Q$ the chosen generators are the primes $p\ge7$.

Let $\mathcal A(X)$ be the set of products $a=\pi_1\pi_2\pi_3$ of chosen generators whose norms $p_i=\N\pi_i$ satisfy
\begin{equation}\label{ranges}
 X^{0.30}\le p_3\le X^{0.31},\qquad X^{0.32}\le p_2\le X^{0.33},
 \qquad X<p_1p_2p_3<2X .
\end{equation}
Then $X^{0.36}\le p_1\le2X^{0.38}$. For large $X$ the three ranges are disjoint, and $a$ determines the triple $(\pi_1,\pi_2,\pi_3)$, by unique factorization of the ideal $(a)$ and the fixed choice of generators. By \eqref{balancepi} every $a\in\mathcal A(X)$ is balanced as well:
\begin{equation}\label{balancea}
 c_F^3(\N a)^{1/n_F}\le|a_v|_{\rm eucl}\le C_F^3(\N a)^{1/n_F}\qquad(v\mid\infty).
\end{equation}

\begin{thm}[Lower bound for the absolute first moment]\label{absthm}
For all sufficiently large $X$,
\[
 \sum_{a\in\mathcal A(X)}|t_F(a)|\,g(\N a/X)\gg_F\widetilde g(1)\,\frac{X}{\log X}.
\]
More precisely, let $T_F(X)=\sum_{a\in\mathcal A(X)}g(\N a/X)$. Then $T_F(X)\asymp_F\widetilde g(1)X/\log X$, and the elements $a\in\mathcal A(X)$ with $|t_F(a)|\ge1/125$ carry at least the proportion $3\mu-2-o(1)$ of the weight $T_F(X)$, where $\mu>2/3$ is the constant in \eqref{mu}.
\end{thm}

\subsection{The idea of the proof}
For a single prime element $\pi$ of norm $p$, the number $t_F(\pi)$ is a normalized cubic exponential sum over $\F_p$. Its size as $\pi$ varies is governed by a horizontal Sato--Tate law that is not known. What is known, by the work of Katz, is the vertical law: for a fixed large prime $p$ the sums
\[
 \frac{1}{2\sqrt p}\sum_{x\in\F_p}\e\Bigl(\frac{vP(x)}{p}\Bigr)\qquad(v\in\F_p^\times)
\]
are distributed according to the semicircle law as the multiplier $v$ varies. Products of primes bring the vertical law into play. By the Chinese remainder theorem,
\[
 t_F(\pi_1\pi_2\pi_3)=\prod_{i=1}^3\bigl(\text{the sum modulo }\pi_i\text{ with multiplier }(\pi_j\pi_k)^{-1}\bigr),
\]
where $\{i,j,k\}=\{1,2,3\}$. The modulus $\pi_i$ now sees a multiplier that varies with the other two primes. If the residues of $\pi_j\pi_k$ modulo $\pi_i$ are equidistributed, then each of the three factors is at least $1/5$ in absolute value for a proportion $\mu>2/3$ of the triples, and all three are for a proportion at least $3\mu-2>0$.

The required equidistribution, on average over $\pi_i$, follows from the large sieve. The large sieve applies when the modulus $p_i$ is smaller than the square root of $X$ by a power of $X$, so that the number of products $\pi_j\pi_k$ is much larger than $p_i$. All prime factors must satisfy this condition. A product of two primes always has a prime factor of norm at least $\sqrt X$, and this is why we take three. The ranges \eqref{ranges} keep all three primes between $X^{0.30}$ and $2X^{0.38}$.

Over a general number field two further points arise. The sum $t_F(a)$ depends on the generator $a$ and not only on the ideal, and the archimedean weight in Theorem~\ref{mainF} sees the position of $a$ in $F_\infty$. This is the reason for the balanced generators \eqref{balancepi}. The large sieve is needed for the lattice $\OO\subset F_\infty$ and is proved in Lemma~\ref{transfer}.

\subsection{Twisted multiplicativity and pointwise bounds}
For $b\in\OO$ and $0\ne a\in\OO$ write
\[
 S_F(b;a)=\sum_{x\in\OO/a\OO}\e\!\left(\tr_{F/\Q}\frac{bP(x)}a\right),
\]
so that $S_F(a)=S_F(1;a)$. Let $c,d\in\OO$ be nonzero and coprime, and choose $\bar c,\bar d\in\OO$ with $c\bar c\equiv1\pmod d$ and $d\bar d\equiv1\pmod c$. Then $d\bar d+c\bar c\equiv1\pmod{cd}$, and hence $1/(cd)\equiv\bar d/c+\bar c/d$ modulo $\OO$. With $\OO/cd\OO\simeq\OO/c\OO\times\OO/d\OO$ this gives the twisted multiplicativity
\begin{equation}\label{crt}
 S_F(1;cd)=S_F(\bar d;c)\,S_F(\bar c;d).
\end{equation}
The same argument gives $S_F(b;cd)=S_F(b\bar d;c)\,S_F(b\bar c;d)$ for every $b\in\OO$.

More generally, $S_F(a)$ is a product of local sums even when the prime ideals dividing $a$ are not principal. By \eqref{psifin} and the Chinese remainder theorem,
\begin{equation}\label{localfact}
 S_F(a)=\prod_{\mathfrak p\mid a}S_{\mathfrak p}(a),\qquad S_{\mathfrak p}(a)=\sum_{x\in\OO_{\mathfrak p}/a\OO_{\mathfrak p}}\psi_{\mathfrak p}\bigl(-P(x)/a\bigr).
\end{equation}

\begin{lem}\label{locbound}
Let $\mathfrak p$ be a prime ideal with residue field of order $q$, and let $\mathfrak p^k$ be the exact power of $\mathfrak p$ dividing $a$. If $\mathfrak p\nmid6\mathfrak d$, then $|S_{\mathfrak p}(a)|\le2q^{k/2}$. If $\mathfrak p\mid6\mathfrak d$, then $|S_{\mathfrak p}(a)|\le C_Fq^{k/2}$. Consequently, with $\omega(\mathfrak a)$ the number of distinct prime ideals dividing $\mathfrak a$,
\begin{equation}\label{pointwise}
 |t_F(a)|\ll_F 2^{\omega((a))}\ll_{F,\epsilon}(\N a)^\epsilon,
 \qquad |t(n)|\le 2^{\omega(n)}\quad ((n,6)=1).
\end{equation}
\end{lem}
\begin{proof}
Let $\mathfrak p\nmid6\mathfrak d$. Then $z\mapsto\psi_{\mathfrak p}(-z/a)$ is a character of $\OO_{\mathfrak p}$ that is trivial on $\mathfrak p^k$ but not on $\mathfrak p^{k-1}$. For $k=1$ the bound $2\sqrt q$ is Weil's bound for a cubic polynomial. Let $k\ge2$, and recall that $P'(x)=3(x-1)(x+1)$ and $P''(\pm1)=\pm6$. If $k=2j$, write $x=x_0+\varpi^jv$. Then $P(x)\equiv P(x_0)+\varpi^jvP'(x_0)$ modulo $\varpi^{2j}$, and the sum over $v$ modulo $\varpi^j$ vanishes unless $x_0\equiv\pm1\pmod{\varpi^j}$. Each of these two classes contributes $q^j$ times a number of absolute value one. If $k=2j+1$, the same argument with the shift $\varpi^{j+1}v$ again selects the classes $x_0\equiv\pm1\pmod{\varpi^j}$. Writing $x_0=\pm1+\varpi^jw$ with $w$ in the residue field, we have $P(x_0)\equiv P(\pm1)\pm3\varpi^{2j}w^2$ modulo $\varpi^{2j+1}$. The sum over $w$ is a quadratic Gauss sum of absolute value $\sqrt q$, and each class contributes $q^j\sqrt q$ in absolute value.

Let $\mathfrak p\mid6\mathfrak d$ and put $b=v_{\mathfrak p}(\mathfrak d)$. The character $\psi_{\mathfrak p}(-z/a)$ has conductor exponent $m=k+b$. After the shift by $\varpi^{\lceil m/2\rceil}$ the inner sum vanishes unless $3(x-1)(x+1)\equiv0$ modulo $\varpi^{\lfloor m/2\rfloor}$. The number of solutions $x$ modulo $\varpi^{\lfloor m/2\rfloor}$ is bounded in terms of $v_{\mathfrak p}(2)$ and $v_{\mathfrak p}(3)$: one of $x-1$, $x+1$ has valuation at most $v_{\mathfrak p}(2)$, and then the other lies in one of two balls of bounded index. When $m$ is odd, the remaining sum over one residue digit is bounded trivially. This gives $O_F(q^{m/2})=O_F(q^{k/2})$ for $m$ large, and the finitely many small exponents are absorbed in the constant.

The bounds \eqref{pointwise} follow from \eqref{localfact}. For the second one we use $2^{\omega(\mathfrak a)}\ll_\epsilon(\N\mathfrak a)^\epsilon$, which holds because a factor $2$ at a prime ideal of norm larger than $2^{1/\epsilon}$ is at most $(\N\mathfrak p)^\epsilon$.
\end{proof}

\begin{rem}\label{sevenrem}
The proof gives the exact value of $S(p^k)$ for $F=\Q$, $p\ge5$ and $k\ge2$. We record the case $p=7$. The two stationary classes $x_0\equiv\pm1$ have the phases $\e(P(\pm1)/7^k)=\e(\mp2/7^k)$. For $k=2j$ this gives $S(7^{2j})=7^j\bigl(\e(-2/7^{2j})+\e(2/7^{2j})\bigr)$, that is,
\[
 t(7^{2j})=2\cos\bigl(4\pi/7^{2j}\bigr)>0 .
\]
For $k=2j+1$ the class of $\pm1$ carries in addition the Gauss sum $\sum_{w\bmod7}\e(\pm3w^2/7)=\mp i\sqrt7$, since $\sum_{w\bmod7}\e(w^2/7)=i\sqrt7$ and $(\frac{3}{7})=-1$. Hence
\[
 t(7^{2j+1})=-i\,\e(-2/7^{2j+1})+i\,\e(2/7^{2j+1})=-2\sin\bigl(4\pi/7^{2j+1}\bigr)<0 .
\]
The negative values tend to $0$, but the signs are strict. We have confirmed both formulas numerically for $7^k\le150000$.
\end{rem}

\subsection{Vertical equidistribution}
Let $\pi$ be one of the chosen generators, of norm $p$. Then $\OO/(\pi)\simeq\F_p$, and the character $x\mapsto\e(\tr_{F/\Q}(x/\pi))$ of $\OO/(\pi)$ is nontrivial because $\mathfrak p\nmid\mathfrak d$. Hence it equals $x\mapsto\e(c_\pi x/p)$ for some $c_\pi\in\F_p^\times$. For $v\in\F_p^\times$ put
\[
 T_p(v)=\frac1{2\sqrt p}\sum_{x\in\F_p}\e(vP(x)/p).
\]
This is a real number in $[-1,1]$, by Weil's bound and because $P$ is odd. For $m\in\OO$ prime to $\pi$,
\begin{equation}\label{localT}
 \frac{S_F(\bar m;\pi)}{\sqrt p}=2\,T_p\bigl(c_\pi m^{-1}\bigr),
\end{equation}
where $m^{-1}$ is the inverse of $m$ in $\F_p$. We single out the multipliers for which this factor is not small:
\[
 U_\pi=\{b\in(\OO/\pi)^\times: |T_p(c_\pi b^{-1})|\ge1/10\},\qquad
 \mu_\pi=\frac{|U_\pi|}p .
\]
The residue $0$ is excluded from $U_\pi$ and counted in the denominator $p$.

\begin{lem}[Katz]\label{katzlem}
As $p\to\infty$ the numbers $T_p(v)$, $v\in\F_p^\times$, become equidistributed in $[-1,1]$ with respect to the semicircle measure $\frac2\pi\sqrt{1-t^2}\,dt$. In particular $\mu_\pi\to\mu$ as $\N\pi\to\infty$, where
\begin{equation}\label{mu}
 \mu=\frac2\pi\int_{\{|t|\ge1/10\}\cap[-1,1]}\sqrt{1-t^2}\,dt=0.872\ldots>\frac23 .
\end{equation}
\end{lem}
\begin{proof}
The polynomial $P$ is odd, its critical points $\pm1$ are simple, and its critical values $\mp2$ are distinct and form a symmetric Sidon set. By \cite[Thm.~7.10.5]{Katz} or \cite[Thm.~6.3]{KS}, the geometric monodromy group of the sheaf on the $v$-line whose trace function is $2\sqrt p\,T_p(v)$ is $\Sp_2$ for all sufficiently large $p$. The sheaf is pure with real traces. For each $j\ge1$ the sheaf attached to the $j$-th symmetric power has conductor bounded independently of $p$, and so the average over $v\in\F_p^\times$ of the corresponding character of $\Sp_2$ is $O_j(p^{-1/2})$. A scalar of absolute value one in the arithmetic normalization does not affect the distribution of the absolute trace. Approximation by polynomials gives the semicircle law for intervals. Since inversion and multiplication by $c_\pi$ permute $\F_p^\times$, the proportion $\mu_\pi$ converges to the semicircle measure of $\{|t|\ge1/10\}$. In \eqref{mu} the symbol $\pi$ in $2/\pi$ is the circular constant.
\end{proof}

\subsection{A large sieve for the lattice of integers}
The next lemma shows that, on average over the chosen primes $\mathfrak p=(\pi)$ in a dyadic range, a sequence supported in a box of $\OO$ falls into the sets $U_\pi$ with the expected frequency $\mu_\pi$.

\begin{lem}\label{transfer}
Let $P_0,M\ge1$. Let $\mathfrak p=(\pi)$ range over a set of the prime ideals chosen above with $P_0\le \N\mathfrak p<2P_0$. Let $(c_m)$ be complex numbers, indexed by the elements $m\in\OO$ with $\max_v |m_v|_{\rm eucl}\le C M^{1/n_F}$, such that $\sum_m|c_m|^2\le CM$. Then
\[
 \left|\sum_{\mathfrak p}\sum_m c_m\bigl(\one_{U_\pi}(m\bmod\mathfrak p)-\mu_\pi\bigr)\right|
 \ll_{F,C} M\sqrt{P_0}+P_0^{3/2}\sqrt M .
\]
If $P_0 M\asymp X$, the same bound holds for the sum with the additional weight $g(\N\mathfrak p\,\N m/X)$.
\end{lem}
\begin{proof}
\emph{Step 1: Fourier expansion modulo $\mathfrak p$.} The function $\one_{U_\pi}-\mu_\pi$ on $\OO/\mathfrak p$ has mean zero. We expand it in the nontrivial additive characters of $\OO/\mathfrak p$. These are the functions $m\mapsto\e(\tr_{F/\Q}(\xi m))$, where $\xi$ runs over the nonzero classes in $\mathfrak p^{-1}\mathfrak d^{-1}/\mathfrak d^{-1}$. By Parseval's identity the Fourier coefficients $u_{\mathfrak p}(\xi)$ satisfy $\sum_\xi|u_{\mathfrak p}(\xi)|^2\le1$. Hence the sum in the lemma equals
\[
 \sum_{\mathfrak p}\sum_{\xi}u_{\mathfrak p}(\xi)A(\xi),\qquad A(\xi)=\sum_mc_m\,\e(\tr_{F/\Q}(\xi m)),
\]
and by the Cauchy--Schwarz inequality its absolute value is at most
\begin{equation}\label{CSsieve}
 \Bigl(\sum_{\mathfrak p}1\Bigr)^{1/2}\Bigl(\sum_{\mathfrak p}\sum_\xi|A(\xi)|^2\Bigr)^{1/2}\ll_F\sqrt{P_0}\,\Bigl(\sum_{\mathfrak p}\sum_\xi|A(\xi)|^2\Bigr)^{1/2}.
\end{equation}

\emph{Step 2: the frequencies are well spaced.} The trace pairing identifies the characters of the lattice $\OO\subset F_\infty\simeq\R^{n_F}$ with the torus $F_\infty/\mathfrak d^{-1}$. The frequencies $\xi$ of Step~1, for all $\mathfrak p$ in the range, are distinct points of this torus. Let $\xi\ne\xi'$ be two of them, attached to $\mathfrak p$ and $\mathfrak q$, where $\mathfrak q=\mathfrak p$ is allowed. Every representative $\zeta$ of $\xi-\xi'$ is a nonzero element of $(\mathfrak p\mathfrak q\mathfrak d)^{-1}$, and therefore $|N_{F/\Q}\zeta|\ge(D_F\N\mathfrak p\,\N\mathfrak q)^{-1}$. Since $|N_{F/\Q}\zeta|\le\max_v|\zeta_v|_{\rm eucl}^{n_F}$, the distance between $\xi$ and $\xi'$ in the torus is $\gg_FP_0^{-2/n_F}$.

\emph{Step 3: the large sieve.} For points of the torus that are $\Delta$-separated, and coefficients supported in a box of side $L$ in $\OO$, the large sieve inequality holds with the constant $O_F((L+\Delta^{-1})^{n_F})$. We recall the proof. By duality it suffices to bound $\sum_m|\sum_\xi b_\xi\e(\tr(\xi m))|^2$ over the box. Majorize the indicator function of the box by a multiple of $w(m/B)$, where $w=|\check h|^2$ for a smooth compactly supported function $h$ with $\int h\ne0$. Then $w\ge0$, $w$ is positive near $0$, and its Fourier transform has compact support. Choose $B=C_F(L+\Delta^{-1})$ so large that the Fourier transform of $w(\cdot/B)$ is supported in a ball of radius less than $\Delta$. By Poisson summation the terms with $\xi\ne\xi'$ vanish, and the diagonal terms are $O_F(B^{n_F})$. With $L\asymp M^{1/n_F}$ and $\Delta\asymp P_0^{-2/n_F}$ we obtain
\[
 \sum_{\mathfrak p}\sum_{\xi}|A(\xi)|^2
 \ll_F (M+P_0^2)\sum_m|c_m|^2\ll_{F,C}(M+P_0^2)M .
\]
Inserting this in \eqref{CSsieve} proves the first assertion.

\emph{Step 4: the weight.} By Mellin inversion, $g(\N\mathfrak p\,\N m/X)$ is an integral over $\tau\in\R$ of $\widetilde g(i\tau)(\N\mathfrak p)^{-i\tau}(\N m)^{-i\tau}X^{i\tau}$, and $\widetilde g(i\tau)$ is integrable. For each $\tau$ the factors of absolute value one are absorbed in $u_{\mathfrak p}$ and in $c_m$ without changing the two bounds on their squared norms.
\end{proof}

\subsection{Proof of Theorem~\ref{absthm}}
\emph{The total weight.} The principal prime ideals are those that split completely in the Hilbert class field. By the Chebotarev density theorem their number up to norm $Y$ is $(1+o(1))Y/(h_F\log Y)$, where $h_F$ is the class number. The ideals of degree at least two contribute $O_F(\sqrt Y)$, and finitely many ideals are excluded. Hence the chosen prime ideals have the same asymptotic count. For fixed $p_2,p_3$, partial summation over $p_1$ gives the weight
\[
 (1+o(1))\,\frac{\widetilde g(1)\,X}{h_F\,p_2p_3\log(X/(p_2p_3))},
\]
uniformly, since $X/(p_2p_3)\ge X^{0.36}$. Two further partial summations, with $p_3=X^\alpha$ and $p_2=X^\beta$, give
\begin{equation}\label{triples}
 T_F(X)\sim \frac{\widetilde g(1)}{h_F^3}\,\frac X{\log X}
    \int_{0.32}^{0.33}\int_{0.30}^{0.31}
       \frac{d\alpha\,d\beta}{\alpha\beta(1-\alpha-\beta)} .
\end{equation}

\emph{Good triples.} For $i\in\{1,2,3\}$ call $a=\pi_1\pi_2\pi_3\in\mathcal A(X)$ good at $i$ if the product $m=\pi_j\pi_k$ of the other two generators reduces modulo $\pi_i$ to an element of $U_{\pi_i}$. We claim that the elements that are good at $i$ carry the weight $(\mu+o(1))T_F(X)$.

Split the ranges of the three norms into dyadic intervals. Fix one such box and let $P_0$ be the size of $p_i$ in it. Then $m=\pi_j\pi_k$ has norm $\asymp M$ with $P_0M\asymp X$. By \eqref{balancepi} it lies in the box $\max_v|m_v|_{\rm eucl}\ll_FM^{1/n_F}$, which contains $O_F(M)$ elements of $\OO$. Let $c_m$ be $1$ if $m$ is such a product and $0$ otherwise. Lemma~\ref{transfer} shows that, within the box, the weight that is good at $i$ differs from the sum of $\mu_{\pi_i}g(\N a/X)$ by
\[
 \ll_F M\sqrt{P_0}+P_0^{3/2}\sqrt M\asymp X\Bigl(P_0^{-1/2}+\frac{P_0}{\sqrt X}\Bigr)\ll X^{0.88},
\]
because $X^{0.30}\le P_0\le2X^{0.38}$. This is where the ranges \eqref{ranges} are used. There are $O((\log X)^3)$ boxes, so that the total error is $o(X/\log X)$. By Lemma~\ref{katzlem}, $\mu_{\pi_i}=\mu+o(1)$ uniformly on $\mathcal A(X)$. This proves the claim.

\emph{Conclusion.} The elements that fail to be good at $i$ carry the weight $(1-\mu+o(1))T_F(X)$. Hence the elements that are good at $1$, $2$ and $3$ simultaneously carry at least the weight $(3\mu-2-o(1))T_F(X)$, and $3\mu-2>0$ by \eqref{mu}. Only the three marginal proportions are used here, and no independence between them. For such an element, \eqref{crt}, its analogue with a multiplier, and \eqref{localT} give
\[
 |t_F(a)|=\prod_{i=1}^32\,\bigl|T_{p_i}\bigl(c_{\pi_i}(\pi_j\pi_k)^{-1}\bigr)\bigr|\ge\Bigl(\frac{2}{10}\Bigr)^3=\frac1{125}.
\]
Together with \eqref{triples} this proves the theorem.\qed

\subsection{Proof of Theorem~\ref{signF}}
By \eqref{balancea}, for $a\in\mathcal A(X)$ the element $a/(\N a)^{1/n_F}$ lies in a fixed compact subset $\mathcal C$ of the group $\{b\in F_\infty^\times:|b|_\infty=1\}$. Choose a smooth function $\beta\ge0$ of compact support on this group that equals $1$ on $\mathcal C$, and put
\[
 H(b)=\beta\bigl(b/|b|_\infty^{1/n_F}\bigr)\,g(|b|_\infty)\qquad(b\in F_\infty^\times).
\]
Then $H\in C_c^\infty(F_\infty^\times)$, $H\ge0$, and the support $\mathcal K$ of $H$ is a compact subset of $\{1<|b|_\infty<2\}$. Moreover $H(a/X^{1/n_F})=g(\N a/X)$ for $a\in\mathcal A(X)$.

We apply the discussion at the beginning of this section with $R_v=X^{1/(3n_F)}$, so that $a/R^3=a/X^{1/n_F}$. Since all terms are nonnegative, Theorem~\ref{absthm} gives
\[
 \Sigma^++\Sigma^-=\sum_{a\ne0}|t_F(a)|\,H(a/X^{1/n_F})\ge\sum_{a\in\mathcal A(X)}|t_F(a)|\,g(\N a/X)\gg_F\frac{X}{\log X}.
\]
By Theorem~\ref{upperthm}, $\Sigma^+-\Sigma^-=O_F(X^{5/6}\log X)=o(X/\log X)$. Hence $\Sigma^\pm\gg_FX/\log X$ for both signs, by \eqref{plusminus}. Since $H\le\|H\|_\infty$ and $H$ vanishes outside $\mathcal K$,
\[
 \sum_{\substack{a\in\OO\\a/X^{1/n_F}\in\mathcal K}}\max(\pm t_F(a),0)\ge\frac{\Sigma^\pm}{\|H\|_\infty}\gg_F\frac{X}{\log X}.
\]
The number of elements of each sign is $\gg_{F,\epsilon}X^{1-\epsilon}$ by \eqref{pointwise}.\qed

Note the different roles of the two inputs. The lower bound was obtained on products of three primes, while the upper bound of Theorem~\ref{upperthm} concerns all elements of the box. The conclusion therefore concerns all elements of the box, and it does not locate the sign changes among almost primes. Over $\Q$ this is achieved in the next section by sieving the signed sum.

\section{The rational sieve and almost-prime sign changes}\label{secsieve}
In this section $F=\Q$, and we prove Theorem~\ref{signthm}. Let $g\ge0$ be the function fixed in Section~\ref{secabs}. For an integer $u\ge4$ put
\[
 z=X^{1/u},\qquad P(z)=\prod_{p<z}p .
\]
We call an integer $n$ rough if $(n,P(z))=1$, that is, if all its prime factors are at least $X^{1/u}$. A rough integer $n<2X$ has at most $u$ prime factors once $X>2^u$.

\subsection{Strategy}
We argue as in Section~\ref{secabs}, with all sums restricted to rough integers. Two estimates are needed.

The first is a lower bound for the absolute moment. The elements of $\mathcal A(X)$ are products of three primes larger than $X^{0.30}$, and so they are rough when $u\ge4$. By Theorem~\ref{absthm} for $F=\Q$, where the chosen generators are the primes $p\ge7$, there is an absolute constant $c_0>0$ such that for every fixed $u\ge4$ and all sufficiently large $X$
\begin{equation}\label{absrough}
 \sum_{(n,P(z))=1}|t(n)|g(n/X)\ge c_0\,\widetilde g(1)\,\frac{X}{\log X} .
\end{equation}
The constant $c_0$ does not depend on $u$.

The second is an upper bound for the signed moment over rough integers, which is the main result of this section.

\begin{prop}[Signed sum over rough integers]\label{siftedprop}
There is a function $H_*(u)$ with $H_*(u)\to0$ as $u\to\infty$ such that, for every fixed sufficiently large integer $u$,
\begin{equation}\label{sifted}
 \left|\sum_{(n,P(z))=1} t(n)g(n/X)\right|
 \le \bigl(\widetilde g(1)H_*(u)+o_{g,u}(1)\bigr)\frac{X}{\log X}\qquad(X\to\infty).
\end{equation}
One may take $H_*(u)\ll (u^2+2u)\bigl((u/16)^{-u/16}+(u/5)^{-u/5}\bigr)$ with an absolute implied constant.
\end{prop}

Both sides of \eqref{absrough} and \eqref{sifted} have the order $X/\log X$. The point is that the constant in \eqref{sifted} tends to $0$ as $u$ grows while $c_0$ is fixed. For large $u$ the signed sum is therefore smaller than the absolute sum, and both signs must occur. The price is that the integers have up to $u$ prime factors.

Proposition~\ref{levelprop} bounds the signed sum over the multiples of $d$, for every squarefree $d$. A sieve passes from such divisor sums to the sum over rough integers, but only for sequences of nonnegative numbers, and $t(n)$ changes sign. Following Fouvry and Michel \cite{FM}, we therefore apply the sieve to nonnegative sequences. Let $b_n\ge0$ be a simple arithmetic function with $|t(n)|g(n/X)\le b_n$, and put $a_n^\pm=b_n\pm t(n)g(n/X)\ge0$. Then
\begin{equation}\label{FMidea}
 \pm\sum_{(n,P(z))=1}t(n)g(n/X)=\sum_{(n,P(z))=1}a_n^\pm-\sum_{(n,P(z))=1}b_n .
\end{equation}
For the first sum on the right we use an upper-bound sieve. Its divisor sums have the same main term as those of $b_n$, because by Proposition~\ref{levelprop} the signed part is small and goes into the remainder. For the second sum we use an asymptotic formula. When $u$ is large, the upper-bound sieve is almost sharp, the two main terms almost cancel, and what remains is $H_*(u)X/\log X$.

\subsection{The comparison sequences}
Let $\Omega(n)$ be the number of prime factors of $n$ counted with multiplicity, and $\omega(n)$ the number of distinct prime factors. Define
\[
 b_n=\one_{2\nmid n}\,2^{\Omega(n)}g(n/X),\qquad
 a_n^\pm=b_n\pm\one_{(n,6)=1}\, t(n)g(n/X).
\]
By \eqref{pointwise} we have $|t(n)|\le2^{\omega(n)}\le2^{\Omega(n)}$ for $(n,6)=1$, and hence $a_n^\pm\ge0$. For a rough integer $n$ and $z>3$ the conditions $2\nmid n$ and $(n,6)=1$ hold automatically, so that \eqref{FMidea} is valid for these sequences. Two choices in the definition are made for convenience. The envelope $b_n$ is restricted to odd $n$ because the Dirichlet series of $2^{\Omega(n)}$ over all $n$ has a factor $(1-2^{1-s})^{-1}$ with a pole at $s=1$. It includes the odd multiples of $3$ so that its divisor sums have the same density $2/p$ at every odd prime.

Let $\varrho$ be the multiplicative function on squarefree integers with $\varrho(2)=0$ and $\varrho(p)=2$ for $p>2$. Thus $\varrho(d)=2^{\omega(d)}$ for odd squarefree $d$.

\begin{lem}[Divisor sums of the envelope]\label{envelope}
Put
\[
 H_2(s)=(1-2^{-s})^2\prod_{p\ge3}\frac{(1-p^{-s})^2}{1-2p^{-s}},\qquad
 Z=H_2(1)\,\widetilde g(1)\,X,\qquad Y=Z\log X+b_gX ,
\]
where $b_g=(2\gamma H_2(1)+H_2'(1))\widetilde g(1)+H_2(1)\widetilde g'(1)$ and $\gamma$ is Euler's constant. Then for every squarefree $d\le X$
\begin{equation}\label{bdiv}
 \sum_{d\mid n} b_n=\frac{\varrho(d)}d\,(Y-Z\log d)+r_b(d),\qquad
 r_b(d)\ll_g 2^{\omega(d)}(X/d)^{3/4}.
\end{equation}
\end{lem}
\begin{proof}
If $d$ is even, both sides vanish. We have
\[
 \sum_{2\nmid n}\frac{2^{\Omega(n)}}{n^s}=\prod_{p\ge3}\frac{1}{1-2p^{-s}}=\zeta(s)^2H_2(s).
\]
The product defining $H_2$ converges absolutely and is bounded for $\Re s\ge3/4$, since its factors are $1+O(p^{-2\Re s})$ and $2\cdot3^{-3/4}<1$. By Mellin inversion,
\[
 \sum_{2\nmid m}2^{\Omega(m)}g(m/X')=\frac1{2\pi i}\int_{(2)}\zeta(s)^2H_2(s)\,\widetilde g(s)\,X'^{\,s}\,ds .
\]
We move the line of integration to $\Re s=3/4$. The integral on the new line is $O_g(X'^{\,3/4})$, because $\widetilde g$ decreases rapidly on vertical lines. The double pole at $s=1$ has residue $H_2(1)\widetilde g(1)X'\log X'+b_gX'$. For odd squarefree $d$ we write $n=dm$ and use $2^{\Omega(dm)}=2^{\omega(d)}2^{\Omega(m)}$. Taking $X'=X/d$ gives \eqref{bdiv}.
\end{proof}

\begin{lem}[Divisor sums of $a_n^\pm$]\label{remainders}
For every squarefree $d\le X$,
\[
 \sum_{d\mid n} a_n^\pm=\frac{\varrho(d)}d\,(Y-Z\log d)+r_\pm(d),\qquad
 r_\pm(d)=r_b(d)\pm\sum_{\substack{d\mid n\\(n,6)=1}}t(n)g(n/X).
\]
With $D=X^{1/8}$ the remainders satisfy
\begin{equation}\label{errorsieve}
 \sum_{d\le D}\mu^2(d)\,3^{\omega(d)}\,|r_\pm(d)|
 \ll_{g,\epsilon}X^{23/24+\epsilon}.
\end{equation}
Here $\mu$ is the M\"obius function. It is unrelated to the constant $\mu$ of \eqref{mu}.
\end{lem}
\begin{proof}
The first assertion is Lemma~\ref{envelope} and the definition of $a_n^\pm$. The signed sum in $r_\pm(d)$ is empty if $(d,6)>1$. For $(d,6)=1$ it is $O_g(X^{5/6}\log X)$, uniformly in $d$, by Proposition~\ref{levelprop}. Hence the left side of \eqref{errorsieve} is
\[
 \ll_{g,\epsilon}X^{3/4}\sum_{d\le D}\frac{6^{\omega(d)}}{d^{3/4}}+X^{5/6+\epsilon}\sum_{d\le D}3^{\omega(d)}
 \ll_\epsilon X^{3/4+\epsilon}D^{1/4}+X^{5/6+\epsilon}D ,
\]
and $X^{5/6}D=X^{23/24}$.
\end{proof}

This is the only place where the automorphic input enters the sieve. The uniformity in $d$ of Proposition~\ref{levelprop} is essential, and any level $D=X^{\alpha}$ with $\alpha<1/6$ would do.

\subsection{The two sieve estimates}
We quote two results from Fouvry and Michel \cite{FM}, in our notation. They concern nonnegative sequences whose divisor sums have the form found in Lemmas~\ref{envelope} and \ref{remainders}: a sieve of dimension two, with density $\varrho(p)/p$, and a main term $Y-Z\log d$ that contains a logarithm of $d$. In \cite{FM} the density function is denoted by $\omega$. Put
\[
 V(z)=\prod_{2<p<z}\Bigl(1-\frac2p\Bigr),\qquad x=D^{1/2}=X^{1/16},\qquad\tau=\frac{\log x}{\log z}=\frac u{16},
\]
and let $\sigma_2$ be the function of the Selberg sieve in dimension two. For fixed sufficiently large $u$ and large $X$ the condition $\exp((\log x)^{6/7})\le z\le\sqrt x$ of \cite{FM} is satisfied.

\emph{An upper bound for $a_n^\pm$.} By \cite[Prop.~3.1, Cor.~3.1 and (3.11)]{FM} and \eqref{errorsieve},
\begin{equation}\label{FMupper}
 \sum_{(n,P(z))=1} a_n^\pm
 \le \frac{V(z)}{\sigma_2(2\tau)}
 \left(Y+2Z\log z+O_u\left(\frac{Y+Z\log z}{\log z}\right)\right)
 +O_{g,\epsilon}(X^{23/24+\epsilon}).
\end{equation}
The term $2Z\log z$ comes from the term $-Z\log d$ in the divisor sums.

\emph{An asymptotic formula for $b_n$.} By \cite[Prop.~4.1, Lemma~4.2 and (5.10)]{FM},
\begin{equation}\label{FMenv}
 \sum_{(n,P(z))=1} b_n
 =\widetilde g(1)\,\mathrm e^{-2\gamma}(u^2+2u)
    \bigl(1+O((u/5)^{-u/5})\bigr)\frac X{\log X}
    +o_{g,u}\Bigl(\frac{X}{\log X}\Bigr).
\end{equation}

\begin{proof}[Proof of Proposition~\ref{siftedprop}]
We first evaluate the main term of \eqref{FMupper}. By the definitions of $H_2$ and $V$ and by Mertens's theorem,
\[
 H_2(1)V(z)=\prod_{p<z}\Bigl(1-\frac1p\Bigr)^2
       \prod_{p\ge z}\frac{(1-1/p)^2}{1-2/p}
 \sim \frac{\mathrm e^{-2\gamma}}{(\log z)^2} .
\]
Since $Y=Z\log X+O_g(X)$, $Z=H_2(1)\widetilde g(1)X$ and $\log z=(\log X)/u$,
\[
 V(z)\,(Y+2Z\log z)\sim\widetilde g(1)\,\mathrm e^{-2\gamma}\,X\,\frac{\log X+2\log z}{(\log z)^2}
 =\widetilde g(1)\,\mathrm e^{-2\gamma}(u^2+2u)\frac{X}{\log X}.
\]
The term with $O_u$ in \eqref{FMupper} is smaller by a factor $\log z$, and the last term is negligible. Hence
\[
 \sum_{(n,P(z))=1} a_n^\pm\le\Bigl(\frac{\widetilde g(1)\,\mathrm e^{-2\gamma}(u^2+2u)}{\sigma_2(u/8)}+o_{g,u}(1)\Bigr)\frac{X}{\log X}.
\]
We subtract \eqref{FMenv} and use \eqref{FMidea}. By \cite[(5.8)]{FM}, $1/\sigma_2(v)=1+O((v/2)^{-v/2})$ for large $v$. With $v=u/8$ this gives \eqref{sifted} for both signs, with
\[
 H_*(u)\ll (u^2+2u)\bigl((u/16)^{-u/16}+(u/5)^{-u/5}\bigr).
\]
The implied constants in these estimates for large $u$ are absolute. The limit $X\to\infty$ is taken with $u$ fixed.
\end{proof}

\subsection{Proof of Theorem~\ref{signthm}}
Put
\[
 \Sigma^\pm=\sum_{(n,P(z))=1}\max(\pm t(n),0)\,g(n/X).
\]
By \eqref{absrough}, $\Sigma^++\Sigma^-\ge c_0\,\widetilde g(1)X/\log X$. Choose $u_0\ge4$ such that Proposition~\ref{siftedprop} applies and $H_*(u)<c_0/2$ for all $u\ge u_0$. For fixed $u\ge u_0$ and large $X$ we then have $|\Sigma^+-\Sigma^-|\le(c_0/2+o(1))\widetilde g(1)X/\log X$, and therefore
\[
 \Sigma^\pm\ge\Bigl(\frac{c_0}4-o(1)\Bigr)\widetilde g(1)\frac{X}{\log X}
\]
for both signs.

It remains to pass from the weighted sums to a count of squarefree integers. The function $g$ is supported in $(1,2)$, so that only $X<n<2X$ occur. Such a rough integer has $\Omega(n)\le u$ when $X>2^u$, because $u+1$ prime factors would give $n\ge X^{(u+1)/u}>2X$. Hence each term of $\Sigma^\pm$ is at most $2^u\|g\|_\infty$. The number of rough $n<2X$ divisible by the square of a prime is at most $\sum_{p\ge z}2X/p^2\ll X^{1-1/u}$, and their contribution to $\Sigma^\pm$ is $o(X/\log X)$. Removing them and dividing by $2^u\|g\|_\infty$ we obtain
\[
 \#\{X<n<2X: n\text{ squarefree},\ P^-(n)\ge X^{1/u},\ \pm t(n)>0\}\gg_uX/\log X .
\]
Since $t(n)$ and $S(n)$ have the same sign, this is Theorem~\ref{signthm}.\qed

\end{document}